\documentclass[pdflatex,sn-mathphys-num]{sn-jnl}
\usepackage{amsmath,amsfonts,etoolbox}
\theoremstyle{thmstyleone}
\newtheorem{theorem}{Theorem}[section]
\newtheorem{lemma}[theorem]{Lemma}
\newtheorem{proposition}[theorem]{Proposition}
\numberwithin{equation}{section}
\appto\normalsize{\abovedisplayskip=6.5pt plus 2pt minus 1pt\belowdisplayskip=\abovedisplayskip}
\newcommand{\R}{\mathbb{R}}
\newcommand{\tr}{\operatorname{tr}}
\newcommand{\diam}{\operatorname{diam}}
\newcommand{\spanof}{\operatorname{span}}
\hypersetup{pdftitle={Sharp Steklov bounds and quantitative rigidity of convex domains},pdfauthor={Zhishu Wang},bookmarksdepth=2}

\makeatletter
\g@addto@macro\ps@headings{\let\@oddhead\@empty\let\@evenhead\@empty}
\patchcmd{\@maketitle}{Corresponding author(s). E-mail(s):}{Corresponding author. E-mail}{}{}
\patchcmd{\email}{;\ }{}{}{}
\patchcmd{\keywords}{\keywordname:}{\keywordname.}{}{}
\makeatother

\begin{document}
\title{\textbf{Sharp Steklov bounds and quantitative rigidity of convex domains}}
\author*[1]{\fnm{Zhishu} \sur{Wang}}\email{2531051071@st.btbu.edu.cn}
\affil*[1]{\orgdiv{School of Mathematics and Statistics}, \orgname{Beijing Technology and Business University}, \orgaddress{\city{Beijing} \postcode{100048}, \country{China}}}
\abstract{We study quantitative rigidity of the unit ball for the Steklov problem. On a smooth bounded convex domain in $\R^n$ with $n\ge2$ and principal curvatures at least one, the Hausdorff distance $R$ to the nearest unit ball satisfies $R\asymp_n1-\frac1{\sigma_n}$, where $\sigma_n$ is the $n$th positive eigenvalue. The first $n-1$ positive eigenvalues may all approach one with $R$ bounded away from zero. If the principal curvatures are also bounded above by $K>1$, then $R^{n-r+2}\le C_n\frac{(K-1)^{n-r+1}}K(\sigma_r-1)$ for $1\le r<n$, with optimal exponent and sharp dependence on $K$. We prove $\sigma_{n+1}\ge2$ by applying a weighted Poincar\'e inequality to the first derivatives. To obtain $\sigma_{n(n+3)/2}\ge3$, we refine this inequality by solving a weighted Neumann problem. For $\ell=2,3$, we identify the first $j$ in the cluster of degree $\ell$ for which $R\asymp_n1-\frac{\ell}{\sigma_j}$ and prove sharpness by smoothing intersections of unit balls.}

\keywords{Steklov eigenvalues, quantitative rigidity, harmonic polynomials, convex domains, weighted Poincar\'e inequality}
\maketitle

\section{Introduction}
Let $\Omega\subset\R^n$ be a smooth bounded convex domain with $n\ge2$. A nonzero function $f$ is called a Steklov eigenfunction with eigenvalue $\sigma$ if
\[\Delta f=0\quad\text{in }\Omega,\qquad \partial_\nu f=\sigma f\quad\text{on }\Sigma,\]
where $\nu$ is the outward unit normal to $\Sigma=\partial\Omega$. We count the eigenvalues $0=\sigma_0<\sigma_1\le\sigma_2\le\cdots$ with multiplicity. Throughout, we write $\kappa_i$ for the principal curvatures of $\Sigma$, i.e., the eigenvalues of $D\nu|_{T\Sigma}$, and assume $\kappa_i\ge1$. For $\kappa_i\ge c>0$, one can dilate $\Omega$ by $c$, dividing both $\kappa_i$ and $\sigma_j$ by $c$.

With this choice of scale, every such domain satisfies $\sigma_1\ge1$, and only unit balls attain equality \cite[Theorem~1.1]{XX}. Denote by $B_s(z)$ the open ball of radius $s$ about $z$ and by $d_H$ the Hausdorff distance. Writing $B_s=B_s(0)$, we measure the distance to the nearest unit ball by
\[R=\inf_{z\in\R^n}d_H(\overline\Omega,\overline B_1(z)) =1-\operatorname{inrad}(\Omega),\]
where the last equality follows from \eqref{distformula} in Section~\ref{geomsect}. Even if $\sigma_{n-1}$ is close to one, $R$ need not be small. The intersection of the unit balls centered at $\pm te_n$, $0<t<1$, has inradius $1-t$. On both spherical faces, $\nu=x\pm te_n$, so $\partial_\nu x_i=x_i$ for $i<n$. For each sufficiently small fixed $t>0$, the smooth approximations in Section~\ref{examples} satisfy $\kappa_i\ge1$, $R\to t$ and $\sigma_{n-1}\to1$. At the next index, we have $R\asymp_n1-\frac1{\sigma_n}$ (Theorem~\ref{mainmany}).

Escobar extended Payne's planar estimate $\sigma_1\ge\min_\Sigma\kappa_1$ \cite{Payne,PayneErratum} to compact surfaces of nonnegative Gaussian curvature, with geodesic curvature in place of $\kappa_1$ \cite[Theorem~1]{Escobar97}. In dimensions $n\ge3$, he conjectured that $\sigma_1\ge1$ on compact manifolds with $\operatorname{Ric}\ge0$ and $\kappa_i\ge1$ \cite[Conjecture, p.~115]{Escobar99}. Assuming nonnegative sectional curvature, Xia and Xiong \cite[Theorem~1.1]{XX} proved the bound and characterized equality in all dimensions.

In dimension three \cite[Theorem~1.1]{GH} and in every dimension $n\ge100$ \cite[Theorem~1.3]{SWW}, one can put a metric of positive Ricci curvature on a ball with $\kappa_i\ge1$ and $\sigma_1<1$, after rescaling if necessary. Under Escobar's assumptions, one can still bound $\sigma_1$ from below in terms of the rolling radius and curvature near the boundary \cite[Theorem~1.2]{DK}, or the infimum of the radial sectional curvature along minimizing geodesics normal to $\Sigma$ before the cut locus \cite[Theorem~1.1]{LY}.

A smooth bounded domain in $\R^3$ with connected boundary and the Steklov spectrum of a ball is a ball \cite[Theorem~1.15]{PolSher}. More generally, a smooth bounded domain $U\subset\R^n$ with $n\ge3$ is a ball of radius $s$ if $\sigma_j(U)-\sigma_j(B_s)=o(j^{-1/(n-1)})$ as $j\to\infty$, even for disconnected boundary \cite[Theorem~A]{Speciel}. Here, under the curvature assumption $\kappa_i\ge1$, we estimate $R$ from one eigenvalue at a fixed index.

For rotationally symmetric warped product manifolds with nonnegative Ricci curvature and strictly convex boundary, Xiong obtained sharp lower bounds for all distinct Steklov eigenvalues in terms of the principal curvature of the boundary \cite{XiongWarped}. In Theorem~\ref{levels}, we impose no symmetry assumption on the Euclidean domain and count eigenvalues with
multiplicity.

The eigenspace of $\ell$ on $B_1$ consists of the homogeneous harmonic polynomials of degree $\ell$ \cite[Example~1.3.2]{GP}. Its dimension is $n$ for $\ell=1$ and $\frac{n(n+1)}2-1$ for $\ell=2$, so the first quadratic and cubic modes occur at indices $n+1$ and $\frac{n(n+3)}2$, respectively.
\begin{theorem}\label{levels}
If $\kappa_i\ge1$ on $\Sigma$, then one has
\begin{equation}
 \sigma_{n+1}\ge2,\qquad \sigma_{n(n+3)/2}\ge3 .
\end{equation}
Equality in either bound holds if and only if $\Omega$ is a unit ball.
\end{theorem}

Write $H_\ell(\R^m)$ for the space of homogeneous harmonic polynomials of degree $\ell$ in $m$ variables. On either face of the intersection above, every $p\in H_\ell(\R^n)$ independent of $x_n$ satisfies $\partial_\nu p=x\cdot\nabla p=\ell p$. They form a copy of $H_\ell(\R^{n-1})$. Write $d_\ell(m)=\dim H_\ell(\R^m)$, so that for $m\ge1$,
\[d_1(m)=m,\qquad d_\ell(m)=\binom{m+\ell-1}{\ell}-\binom{m+\ell-3}{\ell-2} \qquad(\ell\ge2).\]
Set $d_\ell(0)=0$ for $\ell\ge1$, $N_0=0$ and $N_\ell=\sum_{s=1}^{\ell}d_s(n)$. The eigenvalues of $\Omega$ with $N_{\ell-1}<j\le N_\ell$ constitute the cluster of degree $\ell$. On a ball $B_a$ of radius $a\le1$, every eigenvalue in this cluster equals $\frac{\ell}{a}$, so $1-\frac{\ell}{\sigma_j}=1-a=R$. In the cluster of degree $\ell$, the first index after the $d_\ell(n-1)$ modes just described is
\[J_\ell=N_{\ell-1}+d_\ell(n-1)+1,\quad J_1=n,\quad J_2=\frac{n(n+1)}2,\quad J_3=\frac{(n+3)(n^2+2)}6 .\]
Here and below, $s\asymp_n t$ means $c_nt\le s\le C_nt$ for positive constants depending only on $n$. Such constants may change from line to line.

\begin{theorem}\label{mainmany}
For $\kappa_i\ge1$ and $1\le\ell\le 3$, we have
\begin{equation}\label{tworanks}
 R\asymp_n 1-\frac{\ell}{\sigma_j}\qquad (J_\ell\le j\le N_\ell).
\end{equation}
Each $J_\ell$ is the least index with this property in its cluster. For every sufficiently small fixed $t>0$, there is a sequence of smooth domains with $\kappa_i\ge1$ and $R\to t$ on which $\sigma_j\to\ell$ simultaneously for all $1\le\ell\le3$ and $N_{\ell-1}<j<J_\ell$.
\end{theorem}

In $\R^3$, for instance, $x_1^2-x_2^2$ and $x_1x_2$ span $H_2(\R^2)$, and both Hessians annihilate $e_3$. Along the approximating sequence, $\sigma_4$ and $\sigma_5$ tend to $2$, whereas $\sigma_6-2$ stays bounded away from zero.

If $f$ is harmonic on $B_1$ and smooth up to the boundary, then the averages of $\nabla f$ and $D^2f$ against any radial probability density are $\nabla f(0)$ and $D^2f(0)$, respectively. On $\Omega$, let $b$ be the volume centroid and take the weight $V=d-\frac12d^2$ of Xia and Xiong \cite{XX}, where $d(x)=\operatorname{dist}(x,\Sigma)$. For a linear combination $f$ of the first $J_2$ nonconstant eigenfunctions with $\int_\Omega\nabla f=0$, we obtain from \eqref{affine2}, \eqref{weightineq} and \eqref{spectral} that
\[\int_\Omega|\nabla f-A_f(x-b)|^2\,dx\le 2(\sigma_{J_2}-2)\int_\Omega|\nabla f|^2\,dx,\qquad A_f=\frac{\int_\Omega VD^2f\,dx}{\int_\Omega V\,dx}.\]
When $\sigma_{J_2}-2<\frac12$, the map $f\mapsto A_f$ is injective, and its image has dimension at least $J_2-n=d_2(n-1)+1$. Given a unit vector $e$, we can choose $A_f\ne0$ orthogonal to all symmetric trace-free matrices annihilating $e$, since these matrices form a space of dimension $d_2(n-1)$. The restriction of $A_f$ to $e^\perp$ as a bilinear form is a scalar multiple of the Euclidean metric. Hence $|A_fe|^2\ge\frac12|A_f|^2$. Let $e$ be a unit eigenvector corresponding to the largest eigenvalue of $P_0=(\int_\Omega V)I-\int_\Omega(x-b)\otimes(x-b)$. Then
\[\tr(A_f^2P_0)\ge \frac12\|P_0\|_{\mathrm{op}}|A_f|^2 .\]
Combining this estimate with \eqref{tracefree} and Lemma~\ref{volmoment}, we obtain $R\le C_n(\sigma_{J_2}-2)$, as shown in Section~\ref{analytic}.

For the cubic modes, we impose $A_f=0$ as well and approximate $D^2f$ by a linear function of $x-b_1$, where $b_1$ is the centroid for $V\,dx$. In applying Nguyen's weighted Poincar\'e inequality \cite{Nguyen} to $g=\partial_i f$, we integrate $g^2$ against $V^\beta$ and $|\nabla g|^2$ against $V^{\beta+1}$. After subtracting the mean gradient of a Neumann solution as in Harg\'e \cite[pp.~292--293]{Harge}, one has, besides the moment term in \eqref{sqmean}, a square and a weighted Poincar\'e deficit. We use both terms to estimate the error in approximating $D^2f$ by $B[x-b_1]$, and then for each fixed $k$, we project the coefficient matrix $(B_{ijk})_{i,j=1}^n$ orthogonally onto the space of symmetric trace-free matrices.

In the equality case of Theorem~\ref{levels}, we use $W=\frac12(1-|x|^2)-\varphi$ from Section~\ref{geomsect}. This weight agrees with $V$ to first order on $\Sigma$. With $W$ in \eqref{weightid}, the additional integral $\int_\Omega D^2\varphi(\nabla f,\nabla f)$ is positive for nonconstant $f$ unless $\Omega$ is a unit ball.

For the first $n$ positive eigenvalues, the sharp upper limits over domains with $\kappa_i\ge1$ are
\begin{equation}\label{bestindividual}
 \limsup_{R\to 0^+}\frac{\sigma_{n-k+1}-1}{R} =\frac{\omega_k\omega_{n-1}}{\omega_{k-1}\omega_n} \qquad(1\le k\le n),
\end{equation}
where $\omega_m$ is the volume of the unit $m$-ball and $\omega_0=1$. The balls $B_{1-t}$ attain the limit for $k=n$. When $k<n$, we let the centers range over a $k$-dimensional disk of radius $t$ and smooth the intersection before letting $t\to0$ (Section~\ref{scales}).

Among domains of given volume, the ball maximizes $\sigma_1$ \cite{Brock}, and the squared Fraenkel asymmetry is bounded by a dimensional multiple of the relative deficit \cite{BDR}. If the perimeter is fixed, the maximizer is the disk among simply connected plane domains \cite{Weinstock} (see also \cite[Theorem~3.1 and Remark~3.2]{CGGS}) and the ball among convex domains in higher dimensions \cite[Theorem~3.1]{BFNT}. For a convex $\Omega$ and a ball $B_s$ of the same perimeter, Gavitone et al.\ \cite[Theorem~1.1]{GLMPT} estimated $\frac1s\min_z d_H(\overline\Omega,\overline B_s(z))$ when $\frac{\sigma_1(B_s)-\sigma_1(\Omega)}{\sigma_1(\Omega)}$ is small. Vinokurov \cite{Vino} used both volume and surface area to obtain sharp upper bounds for $\sigma_1$ and $\sigma_2$ in dimensions $n\ge7$.

Along the smooth approximations to the intersection of two fixed balls, the maximum curvature tends to infinity. If we impose a common upper bound on the principal curvatures, even $\sigma_1$ controls $R$, and the optimal power of $\sigma_r-1$ increases with $r$.

\begin{theorem}\label{mainone}
Suppose that $1\le\kappa_i\le K$ with $K>1$. If $1\le r<n$ and $a=\operatorname{inrad}(\Omega)$, then
\begin{equation}\label{sharpK}
 R^{n-r+2}\le C_n a^{(n-r)/2} \frac{(K-1)^{n-r+1}}{K}\left(1-\frac1{\sigma_r}\right).
\end{equation}
For each fixed $K$, the exponent $\frac1{n-r+2}$ of $\sigma_r-1$ in the bound for $R$ is optimal, and the least constant $C_*$ in $R^{n-r+2}\le C_*(\sigma_r-1)$ satisfies $C_*\asymp_n\frac{(K-1)^{n-r+1}}{K}$. Both the exponent and the order of $C_*$ in $K$ remain optimal even for domains arbitrarily close to the unit ball and invariant under all coordinate reflections.
\end{theorem}

Let $\bar x$ be the boundary centroid. For $|e|=1$, the centered coordinate $p_e=e\cdot(x-\bar x)$ has Rayleigh quotient $\frac{|\Omega|}{\int_\Sigma p_e^2\,dS}$. In proving \eqref{bestindividual}, we minimize the sum of the denominators over orthonormal $k$-tuples. After a translation, one can write $\overline\Omega+C=\overline B_1$ for a compact convex set $C$ of circumcenter zero and circumradius $R$. If $E$ is the span of a minimizing tuple, then $d_H(R^{-1}C,\overline B_1\cap E)\to0$ along any sequence attaining the limit in \eqref{bestindividual} (Proposition~\ref{block}).

For \eqref{sharpK}, we take $E$ to be the span of a maximizing $r$-tuple. As in the proof of Theorem~4 in \cite{Serres}, let $u$ be harmonic in $\Omega$ with $\partial_\nu u=p_e$ on $\Sigma$. Then $\int_\Omega|\nabla u-e|^2\le|\Omega|-\int_\Sigma p_e^2$. Estimating the trace of $\nabla u-e$ and extending $\nu-x$ as the gradient of a convex function $\varphi$, one obtains
\[\int_\Omega D^2\varphi(e,e)\le\frac{C_n}a \left(|\Omega|-\int_\Sigma p_e^2\right).\]
Set $k=n-r$, $L=1-\frac1K$ and $q=P_{E^\perp}(x+\nabla\varphi)$, so that $q=P_{E^\perp}\nu$ on $\Sigma$. If $\sigma_r<\frac43$, the projection onto $E$ of each level set with $|q|<c_n\frac RL$ contains an $r$-ball of radius $c_n\sqrt a$.

The Jacobian of $x\mapsto(P_E x,q)$ is at most $K^k$. Integrating over $|q|<c_n\frac RL$ and using the preceding bound in the $r$ chosen directions, we find
\[c_n a^{(r-1)/2}\frac{R^{k+2}}{K^k L^{k+1}}\le \int_\Omega\tr_E D^2\varphi\le \frac{C_n|\Omega|}a\left(1-\frac1{\sigma_r}\right).\]
Substitution of $|\Omega|\le C_n a^{(n+1)/2}$ and $K^kL^{k+1}=\frac{(K-1)^{k+1}}K$ gives \eqref{sharpK} in this case. On the domains constructed in Section~\ref{scales}, $\sigma_r-1$ is of order $\frac{K}{(K-1)^{k+1}}R^{k+2}$.

For a fixed $\ell$ and small $R$, one can also compare $\sigma_{N_{\ell-1}+i}-\ell$ with $\sigma_{s+1}-1$ up to an error of order $R^2$. There are $d_\ell(s+1)-d_\ell(s)$ indices $i$ associated with a given $s$.
\begin{theorem}\label{allranks}
Fix an integer $\ell\ge1$. There exist $c_1,c_2,r_0>0$, depending only on $n,\ell$, such that if $R\le r_0$, $0\le s<n$ and $d_\ell(s)<i\le d_\ell(s+1)$, with $s,i$ integers, then
\begin{equation}\label{crossrank}
 c_1(\sigma_{s+1}-1)-c_2R^2\le \sigma_{N_{\ell-1}+i}-\ell \le c_2(\sigma_{s+1}-1+R^2).
\end{equation}
At the last $d_\ell(n)-d_\ell(n-1)$ indices, one has
\begin{equation}\label{localall}
 c_1R\le\sigma_j-\ell\le c_2R\qquad (J_\ell\le j\le N_\ell).
\end{equation}
If $d_\ell(n-1)>0$, then for each sufficiently small fixed $t>0$, there is a sequence of smooth domains with $\kappa_i\ge1$ and $R\to t$ for which $\sigma_j\to\ell$ at every index $N_{\ell-1}<j<J_\ell$.
\end{theorem}

In dimension three, $d_2(1)=0$ and $d_2(2)=2$. Applying \eqref{crossrank} to the five quadratic modes, we compare $\sigma_4-2$ and $\sigma_5-2$ with $\sigma_2-1$, and the other three shifts with $\sigma_3-1$. The last three shifts are of order $R$. For $k=1$ and fixed $\rho$ in Proposition~\ref{twoscales}, however, $\sigma_2-1$ is of order $R^3$, smaller than the error allowed in the comparison for the first two.

For a fixed smooth radial perturbation of the ball, the Dirichlet-to-Neumann operator depends analytically on the perturbation parameter. This was proved by Viator and Osting \cite[Theorem~1.1]{VOanalytic} in dimensions two and three, and by Tan and Viator \cite{TVanalytic} in higher dimensions. Alland and Viator \cite{AV} obtained first- and second-order expansions of Steklov eigenvalues for area-normalized perturbations of the disk. At the ball, Viator and Osting \cite[Theorem~2.2]{VO} computed the first variation matrix in dimension three, and Tan and Viator \cite[Theorem~3.1]{TV} treated dimensions $n\ge4$. In our case, the radial profile may vary with $R$. With the above choice of origin, $|\nu-x|\le R$ on $\Sigma$. Thus $\partial_\nu p-\ell p=(\nu-x)\cdot\nabla p=O(R)$ for fixed $p\in H_\ell(\R^n)$. On projecting $p$ onto the span of the eigenfunctions in its cluster, the Rayleigh quotient changes by at most $C_{n,\ell}R^2$.

Let $h_C$ be the support function of $C$ and $B_{\ell,C}$ the first variation form with normal velocity $-h_C$. Integrating the divergence of $(\nabla h_C\cdot\nabla p)\nabla p$ over $B_1$ for $\ell\ge2$, we obtain
\[\ell B_{\ell,C}(p,p)- \frac{\sum_{j=1}^n B_{\ell-1,C}(\partial_jp,\partial_jp)}{n+2\ell-3} =\int_{B_1}D^2h_C(\nabla p,\nabla p)\,dx .\]
As $h_C$ is convex, the integral on the right is nonnegative. Iteration down to degree one gives a lower bound in terms of the sum of $B_{1,C}(\partial_Ip,\partial_Ip)$ over ordered derivatives of order $\ell-1$. For the reverse bound, one applies Cauchy--Schwarz to $D^2h_C$. In particular, $p\in\ker B_{\ell,C}$ if and only if $\partial_e p=0$ for all $e\in\spanof(C-C)$, where $C-C=\{x-y\mid x,y\in C\}$.

\section{The geometry of the domain and two weights}\label{geomsect}
At each $x\in\Sigma$, the closed unit ball centered at $x-\nu(x)$ contains $\overline\Omega$ by Blaschke's rolling theorem \cite[Theorem~2.2]{DT}. Each such ball lies in the supporting half-space at $x$. Thus $\overline\Omega$ is the intersection of these balls. By Maehara's theorem (see \cite[Theorems~4 and~5]{Maehara} and \cite[Theorem~1.12]{AF}), there is a compact convex set $C$ such that
\begin{equation}\label{complement}
 \overline\Omega+C=\overline B_1 .
\end{equation}
For a compact convex set $D$, write $h_D(x)=\max_{y\in D}x\cdot y$. On $S^{n-1}$, $h_C=1-h_\Omega$, where $h_\Omega=h_{\overline\Omega}$. In particular, $h_C$ is smooth even if $C$ has empty interior. At the normal $\theta$, the support point and its differential on $\theta^\perp$ are
\[X_D(\theta)=h_D(\theta)\theta+\nabla_S h_D(\theta),\qquad dX_D=\nabla_S^2h_D+h_DI\qquad (D=\overline\Omega,C),\]
where $\nabla_S$ and $\nabla_S^2$ denote the spherical gradient and Hessian \cite[pp.~116--119]{Schneider}. On differentiating $\nu(X_\Omega(\theta))=\theta$, we see that $dX_\Omega=(D\nu|_{T\Sigma})^{-1}$ has eigenvalues $\frac1{\kappa_i}$. Hence $0<dX_\Omega\le I$ and $0\le dX_C=I-dX_\Omega\le I$.

The norm $\|h_D\|_\infty$ on the sphere equals $\max_{y\in D}|y|$. Using support functions to compute $d_H$ \cite[Lemma~1.8.14]{Schneider}, we get
\[R=\inf_{z\in\R^n}\|h_C+z\cdot\theta\|_\infty =\min_{z\in\R^n}\max_{p\in C}|z+p|.\]
We translate $\overline\Omega$ and $C$ in opposite directions so that the smallest ball enclosing $C$ is centered at zero. If the center were outside $C$, its projection onto $C$ would be strictly closer to every point of $C$, contrary to minimality. By \eqref{complement}, $\overline B_s(x)\subset\overline\Omega$ if and only if $\overline B_s(x)+C\subset\overline B_1$, or equivalently $s+\max_{p\in C}|x+p|\le1$. The largest admissible $s$ at fixed $x$, and its maximum over $x\in\overline\Omega$, are
\begin{equation}\label{distformula}
 d(x)=1-\max_{p\in C}|x+p|\quad(x\in\overline\Omega),\qquad a=\operatorname{inrad}(\Omega)=1-R>0 .
\end{equation}
A point $y$ is the center of a closed unit ball containing $\Omega$ if and only if $-y\cdot\theta\le1-h_\Omega(\theta)=h_C(\theta)$ for all $\theta\in S^{n-1}$, i.e., $y\in-C$. In Maehara's notation, $(\overline\Omega,-C)$ is a pair of constant width one. For the common center and the relation $a+R=1$, see \cite[Theorem~1]{Maehara} and \cite[Lemma~3.2]{AF}. In these coordinates,
\begin{equation}\label{centred}
 0\in C\subset\overline B_R,\qquad B_a\subset\Omega\subset B_1 .
\end{equation}
At a common normal $\theta$, $X_\Omega(\theta)+X_C(\theta)=\theta$, or equivalently,
\begin{equation}\label{normalerror}
 \nu(x)-x=X_C(\nu(x)),\qquad |\nu(x)-x|\le R \quad(x\in\Sigma).
\end{equation}
The normal and tangential components of $X_C$ satisfy $h_C^2+|\nabla_S h_C|^2\le R^2$, and $\|\nabla_S^2h_C\|_{\mathrm{op}}\le1+R$ by the bound on $dX_C$. Along an arc of length $s$, the gradients at its endpoints, compared by parallel transport, differ by at most $\min\{2R,(1+R)s\}$. Interpolating between the two bounds, we obtain
\[\|h_\Omega-1\|_{C^1}\le2R,\qquad \|h_\Omega-1\|_{C^{1,\alpha}}\le C(n,\alpha)R^{1-\alpha} \quad(0<\alpha<1).\]

In estimating traces in Section~\ref{moments}, we shall use the following bounds in terms of the inradius $a$.

\begin{lemma}\label{geometry}
With the choice of origin in \eqref{centred},
\begin{equation}\label{collapse}
 \Omega\subset B_{\sqrt{1-R^2}},\qquad |\Sigma|\le \frac{n|\Omega|}{a},\qquad |\Omega|\le C_n a^{(n+1)/2}.
\end{equation}
For some unit vector $e$, the width $h_\Omega(e)+h_\Omega(-e)$ is at most $(n+1)a$.
\end{lemma}
\begin{proof}
Bezdek \cite[Lemma~12]{Bezdek} estimated the enclosing radius for a finite intersection of balls. In our notation, for the compact set $C$ in \eqref{centred} and any $x\in\R^n$,
\begin{equation}\label{radiusineq}
 \max_{p\in C}|x+p|^2\ge R^2+|x|^2 .
\end{equation}
Indeed, a ball centered at $-tx$, $0<t<1$, and containing $C$ has radius at least $R$. Expanding $|t(x+p)+(1-t)p|^2$ gives
\[R^2\le\max_{p\in C}|tx+p|^2 \le t\max_{p\in C}|x+p|^2+(1-t)R^2-t(1-t)|x|^2 .\]
Dividing by $t$ after subtraction of $(1-t)R^2$ and letting $t\downarrow0$, we obtain \eqref{radiusineq}. For $x\in\Omega$, $\max_{p\in C}|x+p|<1$ by \eqref{distformula}, so $|x|^2<1-R^2=a(1+R)\le2a$. On the boundary, $x\cdot\nu\ge a$, so $a|\Sigma|\le\int_\Sigma x\cdot\nu\,dS=n|\Omega|$.

By Steinhagen's theorem \cite{Steinhagen,BH}, $\Omega$ lies in a slab of width at most $(n+1)a$. As each parallel section has area at most $\omega_{n-1}(2a)^{(n-1)/2}$, we get $|\Omega|\le (n+1)a\omega_{n-1}(2a)^{(n-1)/2}$.
\end{proof}

On $\Sigma$, the vector $\nu-x$ and the gradient of $\frac12(1-|x|^2)$ have the same tangential component. With an upper bound on the principal curvatures, we can prescribe the normal derivative as well.

\begin{lemma}\label{extension}
Assume $1\le\kappa_i\le K$, $K>1$, and put $L=1-\frac1K$. Then $R\le L$ and, for any unit vectors $\theta,\eta$,
\begin{equation}\label{touch}
 h_C(\eta)\ge \frac{R^2}{2L},\qquad X_C(\theta)\cdot\eta\ge h_C(\eta)-L(1-\theta\cdot\eta).
\end{equation}
There is a convex function $\varphi\in C^{1,1}(\R^n)$ with $0\le D^2\varphi\le(K-1)I$ almost everywhere such that
\begin{equation}\label{extensiondata}
 \varphi(x)=\frac{1-|x|^2}{2},\qquad \nabla\varphi(x)=\nu(x)-x\quad (x\in\Sigma).
\end{equation}
If $R>0$, then $D^2\varphi$ is positive definite on a set of positive measure in $\Omega$.
\end{lemma}
\begin{proof}
The ball $\overline B_{1/K}$ is a Minkowski summand of $\overline\Omega$ because $\kappa_i\le K$ \cite[Theorem~3.2.12]{Schneider}. For the other summand $D$, $h_D=h_\Omega-\frac1K=L-h_C$, so $C+D=\overline B_L$. If $p=X_C(\theta)$, then $L\theta-p=X_D(\theta)$ belongs to $D$, and
\[C+(L\theta-p)\subset\overline B_L,\qquad h_C(\eta)+(L\theta-p)\cdot\eta\le L .\]
Solving for $p\cdot\eta$ gives the second bound in \eqref{touch}. Taking $x=L\theta-p$ in \eqref{radiusineq}, we get $R^2+|p-L\theta|^2\le L^2$. Thus $R\le L$ and
\[h_C(\theta)\ge L-\sqrt{L^2-R^2}\ge \frac{R^2}{2L}.\]

Given $x,y\in\Sigma$, put $p=\nu(x)-x$ and $q=\nu(y)-y$. With $\theta=\nu(y)$ in the inclusion above, $p\in\overline B_L(q-L\nu(y))$. Expanding the square gives $2\nu(y)\cdot(q-p)\ge\frac{|p-q|^2}{L}$, whence
\[\frac{|x|^2-|y|^2}2-p\cdot(y-x) =\frac{1-|y+p|^2}2 =\nu(y)\cdot(q-p)-\frac{|p-q|^2}2 \ge \frac{|p-q|^2}{2(K-1)} .\]
By Azagra, Le Gruyer and Mudarra \cite[Theorem~2.4]{ALM}, we may extend the data in \eqref{extensiondata} to a convex function $\varphi$ on $\R^n$ with $\operatorname{Lip}(\nabla\varphi)\le K-1$.

Suppose $R>0$. By \eqref{touch}, $C$ contains $\overline B_{R^2/(2L)}$. For $p\in\operatorname{int}C$, the function $\varphi(x)-p\cdot x$ has outward derivative $h_C(\nu)-p\cdot\nu>0$ on $\Sigma$. Any minimum on $\overline\Omega$ must therefore occur at an interior point $x$, with $\nabla\varphi(x)=p$. Applying the area formula to the Lipschitz map $\nabla\varphi$ \cite[Theorem~3.2.3(1)]{Federer}, we obtain
\[\int_\Omega\det D^2\varphi\,dx =\int_{\R^n}\#\{x\in\Omega\mid\nabla\varphi(x)=p\}\,dp\ge |C|>0.\]
Since $D^2\varphi\ge0$ a.e., it is positive definite on a set of positive measure.
\end{proof}

On a fixed smooth domain, choose $K>1$ and $\varphi$ as in Lemma~\ref{extension} and set
\[V=d-\frac{d^2}{2},\qquad W=\frac{1-|x|^2}{2}-\varphi .\]
Both weights vanish on $\Sigma$ with gradient $-\nu$, and $-D^2W=I+D^2\varphi\ge I$ almost everywhere in $\Omega$. From \eqref{distformula}, we have
\begin{equation}\label{potential}
 \varphi_0(x)=\frac{1-|x|^2}2-V(x) =\max_{p\in C}\left\{x\cdot p+\frac{|p|^2}{2}\right\}.
\end{equation}
As a maximum of affine functions, $\varphi_0$ is convex. Thus $-D^2V\ge I$ in the sense of distributions, and both $V$ and $W$ are positive in $\Omega$. Also, $\frac d2\le V\le d$ since $d\le1$.

For $f$ harmonic in $\Omega$ and smooth up to $\Sigma$, write
\[\mathcal E(f)=\int_\Omega|\nabla f|^2\,dx,\qquad \mathcal Q(f)=\int_\Sigma(\partial_\nu f)^2\,dS-\mathcal E(f).\]
Here and below, matrix norms are Hilbert--Schmidt unless marked $\mathrm{op}$. In \cite[Eq.~(4.6)]{XX}, Xia and Xiong combined a Pohozaev identity with the weighted version of Reilly's formula \cite[Eq.~(14)]{Reilly} due to Qiu and Xia \cite[Theorem~1.1]{QX}. For the weight $W$, we keep the Hessian of $\varphi$ in the identity
\begin{equation}\label{weightid}
 \mathcal Q(f)=\int_\Omega W|D^2f|^2\,dx+ \int_\Omega D^2\varphi(\nabla f,\nabla f)\,dx .
\end{equation}
The field $\nabla W$ is Lipschitz and equals $-\nu$ on $\Sigma$, so by the Pohozaev identity \cite[Lemma~3.1]{PS},
\[\int_\Sigma(\partial_\nu f)^2+\int_\Omega D^2W(\nabla f,\nabla f) =\tfrac12\int_\Sigma|\nabla f|^2+\tfrac12\int_\Omega\Delta W|\nabla f|^2 .\]
Integrating $\Delta|\nabla f|^2=2|D^2f|^2$ twice by parts against $W$ and using $W=0$, $\partial_\nu W=-1$ on $\Sigma$, we can write the right hand side as $\int_\Omega W|D^2f|^2$. Now substitute $D^2W=-I-D^2\varphi$ to obtain \eqref{weightid}. If $R>0$ and $f$ is nonconstant, then $\nabla f$ is analytic and nonzero almost everywhere, while $D^2\varphi$ is positive definite on a set of positive measure. In this case, the last integral in \eqref{weightid} is positive.

For $V$, we shall use
\begin{equation}\label{weightineq}
 \int_\Omega V|D^2f|^2\,dx\le\mathcal Q(f).
\end{equation}
As in \cite[Proposition~3.3 and Eq.~(3.7)]{XX}, we take $V_\epsilon=V$ near $\Sigma$ and mollify $V$ near the cut locus. With the transition region fixed where $V$ is smooth, one can choose the mollification radius so small that $\|V_\epsilon-V\|_\infty\le\epsilon$ and $-D^2V_\epsilon\ge(1-\epsilon)I$. By \cite[Eq.~(4.6)]{XX}, $\int_\Omega V_\epsilon|D^2f|^2\le\mathcal Q(f)+\epsilon\mathcal E(f)$, and we let $\epsilon$ tend to zero.

\section{Weighted variance and the second and third clusters}\label{analytic}

\subsection{A Neumann estimate with two weights}
Let $w\in C(\overline U)$ be positive on a smooth bounded convex domain $U$ and satisfy $-D^2w\ge cI$ in distributions, $c>0$. Write $g_\beta=\frac{\int_U w^\beta g}{\int_U w^\beta}$ and $T_\beta=\int_U w^{\beta+1}$, with $w^0=1$. For $\beta\ge0$ and $g\in C^1(\overline U)$, we use Nguyen's weighted Poincar\'e inequality \cite[Theorem~15, Eq.~(5.5)]{Nguyen} in the form
\begin{equation}\label{basic}
 \mathcal D_\beta(g)=\int_U w^{\beta+1}|Dg|^2 -c(\beta+1)\int_U w^\beta |g-g_\beta|^2\ge0 .
\end{equation}
Here $\mathcal D_\beta^{1/2}$ is a seminorm, also for vector and tensor fields if we sum $\mathcal D_\beta$ over the components.

If $\int_U w^{\beta+1}\nabla g=0$, we can double the coefficient of the variance in \eqref{basic}. Let $d\mu=e^{-F}\,dx$ be a probability measure on $\R^n$, where $F\in C^2$ and $D^2F\ge a_0 I$ for some $a_0>0$. When $\int\nabla g\,d\mu=0$, Cordero-Erausquin, Fradelizi and Maurey \cite[Lemma~2]{CFM} obtained the constant $\frac1{2a_0}$ by applying the Poincar\'e inequality derived from Brascamp--Lieb \cite{BL} to the derivatives of an auxiliary function. For such $g\in H^1(\mu)$, Harg\'e \cite[Theorem~16]{Harge} proved
\[\operatorname{Var}_\mu(g)\le\frac1{2a_0}\int|\nabla g|^2\,d\mu -a_0\left|\int x\left(g-\int g\,d\mu\right)d\mu\right|^2 .\]
One obtains the last term by subtracting the mean gradient of a Poisson solution, a step already implicit in \cite[Lemma~2]{CFM}, as Harg\'e observed in Remark~11. See also \cite[Corollaries~4.3--4.4]{BJ} and, for $g$ with vanishing centered first moment, \cite[Proposition~1.5]{CE}. In \cite[Theorem~1.5]{CLR}, the authors use the same concave weight on both sides and take the mean in the original measure.

On $U$, we take the means of $g$ and $\nabla g$ with respect to $w^\beta dx$ and $w^{\beta+1}dx$, respectively. When $g=\partial_i f$, the latter mean is the $i$th row of the weighted mean Hessian.
\begin{proposition}\label{variance}
Let $U,w,c$ be as in \eqref{basic}. For $\beta\ge0$ and $g\in C^1(\overline U)$,
\begin{equation}\label{remainder}
 2c(\beta+1)\int_U w^\beta |g-g_\beta|^2 \le\int_U w^{\beta+1}|\nabla g|^2+T_\beta|(\nabla g)_{\beta+1}|^2.
\end{equation}
On $B_1$ with $w=\frac{1-|x|^2}{2}$ and $c=1$, linear functions and homogeneous harmonic quadratics attain equality.
\end{proposition}
\begin{proof}
First suppose that $g$ and $w$ are smooth, with $w>0$ on $\overline U$. Subtracting $g_\beta$ from $g$, we may assume that $\int_U w^\beta g=0$ and solve
\[-\operatorname{div}(w^{\beta+1}\nabla u)=w^\beta g\quad\text{in }U, \qquad \partial_\nu u=0\quad\text{on }\partial U .\]
On functions of volume mean zero, the form $\int_U w^{\beta+1}\nabla u\cdot\nabla v$ is coercive. The solution $u$ with this normalization is unique and smooth up to $\partial U$. Write $G=\nabla g$, $Y=\nabla u$ and take inner products in $L^2(U,w^{\beta+1}dx)$. Testing against $g$ gives $\langle G,Y\rangle=\int_U w^\beta g^2$.

With $r=1$ and exponent $-\beta$ in Nguyen's calculation \cite[Eq.~(2.2)]{Nguyen}, one has
\begin{equation}\label{neubochn}
\begin{aligned}
 \int_U w^\beta g^2={}&(\beta+1)\int_U w^{\beta+1}(-D^2w)(\nabla u,\nabla u)\\
 &+\frac1{\beta+2}\int_U w^{\beta+2}
       \bigl((\beta+1)|D^2u|^2+(\Delta u)^2\bigr)\\
 &+\frac{\beta+1}{\beta+2}\int_{\partial U} w^{\beta+2}
            \mathrm{II}(\nabla_{\partial U}u,\nabla_{\partial U}u).
\end{aligned}
\end{equation}
Here $\mathrm{II}(\xi,\xi)=D_\xi\nu\cdot\xi\ge0$ on $\partial U$. Write $m=\beta+1$ and $Z=(\Delta u)Y-D^2u\,Y$. Differentiating $-g=w\Delta u+m\nabla w\cdot Y$ in $\langle G,Y\rangle$ and integrating the term with $\nabla\Delta u$ by parts, we obtain
\[\int_U w^\beta g^2=\int_U w^{m+1}(\Delta u)^2 +m\int_U w^m\bigl(\nabla w\cdot Z-D^2w(Y,Y)\bigr).\]
On $\partial U$, differentiating $\partial_\nu u=0$ along $Y$ gives $Z\cdot\nu=\mathrm{II}(Y,Y)$. In $U$, $\operatorname{div}Z=(\Delta u)^2-|D^2u|^2$, so we get \eqref{neubochn} by integrating by parts with $w^m\nabla w=\frac1{m+1}\nabla(w^{m+1})$.

Let $P$ be the orthogonal projection onto constants, so $PF=F_{\beta+1}$ and $F^\perp=F-PF$. With $\alpha=c(\beta+1)$, we use $-D^2w\ge cI$ in \eqref{neubochn} and write $\int_U w^{\beta+2}|DY|^2=\mathcal D_{\beta+1}(Y)+c(\beta+2)\|Y^\perp\|^2$ to obtain
\[\int_U w^\beta g^2 \ge\alpha\bigl(\|PY\|^2+2\|Y^\perp\|^2\bigr) +\frac{\beta+1}{\beta+2}\mathcal D_{\beta+1}(Y).\]
Completing the squares with $\langle G,Y\rangle=\int_U w^\beta g^2$ yields
\begin{equation}\label{sqmean}
\begin{aligned}
 &\|G\|^2+\|PG\|^2-2\alpha\int_U w^\beta g^2\\
 &\qquad\ge 2\|PG-\alpha PY\|^2+\|G^\perp-2\alpha Y^\perp\|^2
          +\frac{2\alpha(\beta+1)}{\beta+2}\mathcal D_{\beta+1}(Y).
\end{aligned}
\end{equation}
Discarding the three nonnegative terms on the right gives \eqref{remainder}. Testing the Neumann equation against the coordinate functions, one finds $T_\beta PY=\int_U w^\beta xg$. Hence, for $PG=0$, the first square equals $\frac{2\alpha^2}{T_\beta}|\int_U w^\beta xg|^2$, as in Harg\'e's moment correction. In the proof of Proposition~\ref{third}, we use the second square with $\alpha=1$ to replace $G^\perp$ by $2Y^\perp$, and estimate the error of an affine approximation to $Y$ in terms of $\mathcal D_1(Y)$.

For a general weight $w$ possibly vanishing on $\partial U$, translate $U$ so that $0\in U$. For $0<\epsilon<1$, the function $(1-\epsilon)^{-2}w((1-\epsilon)x)$ is positive on a neighborhood of $\overline U$ and has the same Hessian bound as $w$. Mollifying there with sufficiently small radii, we obtain smooth positive weights converging uniformly to $w$ on $\overline U$, still with $-D^2w_\epsilon\ge cI$. We can now pass to the limit in \eqref{basic} and \eqref{remainder}, approximating $g$ in $C^1$ as well.

On $B_1$, with $w=\frac12(1-|x|^2)$ and $g\in H_j(\R^n)$, $j=1,2$, we have $g_\beta=0$ and $-\operatorname{div}(w^{\beta+1}\nabla g)=j(\beta+1)w^\beta g$. Testing against $g$ gives equality in \eqref{remainder}, since $\nabla g$ is constant for $j=1$ and odd for $j=2$.
\end{proof}

\subsection{The first indices of degrees two and three}
Let $(f_i)_{i\ge0}$ be real Steklov eigenfunctions whose traces form an orthonormal basis of $L^2(\Sigma)$. We use $f_i$ also for the trace and write $U_j=\spanof\{f_1,\ldots,f_j\}$. For $f=\sum_{i=1}^j b_i f_i\in U_j$, integration by parts gives
\begin{equation}\label{spectral}
 \mathcal E(f)=\sum_{i=1}^j\sigma_i b_i^2,\qquad \mathcal Q(f)=\sum_{i=1}^j\sigma_i(\sigma_i-1)b_i^2\le(\sigma_j-1)\mathcal E(f).
\end{equation}
In particular, $\sigma_i(\sigma_i-1)=\mathcal Q(f_i)\ge0$ for $i\ge1$, strictly so when $R>0$ by \eqref{weightid}. In the min--max formula for $\sigma_j$, we may restrict the trial spaces to $(j+1)$-dimensional subspaces containing the constants \cite{GP,CGGS}. A subscript $\Omega$ denotes the volume average.

\begin{proof}[Proof of Theorem~\ref{levels}.]
At $j=N_{\ell-1}+1$, $\ell=2,3$, choose a nonzero $f\in U_j$ with $(\nabla f)_\Omega=0$. When $\ell=3$, we require in addition that $\int_\Omega WD^2f=0$. Since $D^2f$ is symmetric and trace-free, there are at most $j-1$ scalar constraints, namely $n$ for $\ell=2$ and $n+d_2(n)$ for $\ell=3$. Apply \eqref{basic} to $\partial_i f$ for $\ell=2$ and \eqref{remainder} for $\ell=3$, taking $w=W$ and $\beta=0$. In the cubic case, the last term of \eqref{remainder} vanishes row by row. Summing in $i$ and using \eqref{weightid} and \eqref{spectral}, we obtain
\[(\ell-1)\mathcal E(f)\le\int_\Omega W|D^2f|^2 \le\mathcal Q(f)\le(\sigma_j-1)\mathcal E(f).\]
Dividing by $\mathcal E(f)>0$ gives $\sigma_j\ge\ell$. If $R>0$, then $\int_\Omega W|D^2f|^2<\mathcal Q(f)$, so $\sigma_j>\ell$. On $B_1$, $\sigma_j=\ell$ \cite[Example~1.3.2]{GP}.
\end{proof}

\subsection{Volume moments and affine approximation}
Let $b_\beta$ be the centroid of $d\mu=V^\beta dx$. Testing \eqref{basic} on linear functions with $w=V$ and $c=1$, we find that the matrix
\[P_\beta=T_\beta I-(\beta+1)\int_\Omega (x-b_\beta)\otimes(x-b_\beta)\,d\mu,\qquad T_\beta=\int_\Omega V^{\beta+1},\]
is positive semidefinite. On the unit ball, it vanishes.
\begin{lemma}\label{volmoment}
If $\beta=0$ or $1$, then $R\le C_n\frac{\|P_\beta\|_{\mathrm{op}}}{T_\beta}$.
\end{lemma}
\begin{proof}
For $y\in\Omega$, $\frac12(y+B_a)\subset\Omega$, so $V\ge\frac d2\ge\frac a4$ on $\frac12\Omega$. Since $V\le a$ on $\Omega$, $(\frac a4)^{\beta+1}2^{-n}|\Omega|\le T_\beta\le a^{\beta+1}|\Omega|$.

As $R<1$, it suffices to consider $\|P_\beta\|_{\mathrm{op}}\le\frac12T_\beta$. Taking a direction $e$ of width at most $(n+1)a$ as in Lemma~\ref{geometry}, we have
\[\tfrac12T_\beta\le(\beta+1)\int_\Omega|e\cdot(x-b_\beta)|^2\,d\mu \le(\beta+1)(n+1)^2a^{\beta+2}|\Omega|,\]
so $a\ge c_n$.

Integration by parts gives $\int_\Omega(x-b_\beta)\cdot\nabla V^{\beta+1}=-nT_\beta$ since $V$ vanishes on $\Sigma$. Substituting $\nabla V=-x-\nabla\varphi_0$ almost everywhere, we get $\tr P_\beta=(\beta+1)\int_\Omega(x-b_\beta)\cdot\nabla\varphi_0\,d\mu$. Writing $b_\beta$ as an integral and interchanging $x$ and $y$, one obtains
\[\tr P_\beta=\frac{\beta+1}{2\mu(\Omega)}\int_{\Omega^2} (x-y)\cdot(\nabla\varphi_0(x)-\nabla\varphi_0(y))\,d\mu(x)d\mu(y).\]
Since $\varphi_0$ is convex, the integrand is nonnegative almost everywhere. We may therefore restrict $x,y$ to $B_{a/2}$ and replace each density by its lower bound $(\frac a4)^\beta$. The mixed terms now integrate to zero. As $a\ge c_n$ and $\mu(\Omega)\le\omega_n$, $\tr P_\beta\ge c_n\int_{B_{a/2}}x\cdot\nabla\varphi_0(x)\,dx$. Choose $p\in C$ of length $R$. By \eqref{radiusineq} and \eqref{potential},
\[x\cdot\nabla\varphi_0(x)\ge\varphi_0(x)-\varphi_0(0) =\varphi_0(x)-\frac{R^2}2\ge(x\cdot p)_+\quad\text{a.e.}\]
Integration over the half-ball $x\cdot p>0$ gives $c_n R\le\tr P_\beta\le n\|P_\beta\|_{\mathrm{op}}$. Now use $T_\beta\le\omega_n$.
\end{proof}

Let $Y$ be a $C^1$ vector field on $\overline\Omega$. For any weight $w$ as in \eqref{basic} with $c=1$, define $P_\beta,b_\beta,T_\beta$ with $w$ in place of $V$. The affine field $Y_\beta+A(x-b_\beta)$, $A=(DY)_{\beta+1}$, has the same $w^\beta$-mean as $Y$. Applying \eqref{basic} to their difference and \eqref{remainder} to $Y$, we obtain
\begin{equation}\label{affine2}
 (\beta+1)\int_\Omega w^\beta|Y-Y_\beta-A(x-b_\beta)|^2 \le\int_\Omega w^{\beta+1}|DY-A|^2\le2\mathcal D_\beta(Y).
\end{equation}
The middle integral equals $\int w^{\beta+1}|DY|^2-T_\beta|A|^2$ and bounds $\mathcal D_\beta(Y-A(x-b_\beta))$ from above. By the triangle inequality for the seminorm $\mathcal D_\beta^{1/2}$,
\begin{equation}\label{tracefree}
 \tr(A P_\beta A^t)=\mathcal D_\beta(A(x-b_\beta)) \le(1+\sqrt2)^2\mathcal D_\beta(Y).
\end{equation}

\begin{proposition}\label{second}
$R\le C_n(1-\frac2{\sigma_{J_2}})$.
\end{proposition}
\begin{proof}
Let $\epsilon=\sigma_{J_2}-2\ge0$. If $\epsilon\ge\frac14$, then $1-\frac2{\sigma_{J_2}}\ge\frac19$ and $R<1$. On the kernel in $U_{J_2}$ of $f\mapsto\int_\Omega\nabla f$, put $Y=\nabla f$ and $A=(D^2f)_1$ with weight $V$. By \eqref{weightineq}, \eqref{spectral} and \eqref{remainder},
\[\mathcal D_0(Y)\le\epsilon\mathcal E(f),\qquad T_0|A|^2\ge(1-\epsilon)\mathcal E(f).\]
In particular, $f\mapsto A$ is injective on this kernel whenever $\epsilon<1$. We may assume $\epsilon<\frac14$, so by \eqref{tracefree}, $\tr(A^2P_0)\le\frac{(1+\sqrt2)^2}{1-\epsilon}\epsilon T_0|A|^2\le8\epsilon T_0|A|^2$.

Let $e$ be a unit eigenvector for the largest eigenvalue of $P_0$. The symmetric trace-free matrices annihilating $e$ form a space $\mathcal K_e$ of dimension $d_2(n-1)$. As the image of $f\mapsto A$ has dimension at least $J_2-n=d_2(n-1)+1$, it contains a matrix $A\perp\mathcal K_e$ of norm one. In an eigenbasis beginning with $e$, the restriction of $A$ as a bilinear form to $e^\perp$ is a scalar multiple of the identity, since it is orthogonal to every symmetric trace-free form there. The scalar is $-\frac{A_{11}}{n-1}$, so
\[1=|A|^2=\frac{n}{n-1}A_{11}^2+2\sum_{i=2}^n A_{i1}^2\le2|Ae|^2,\qquad \tr(A^2P_0)\ge\|P_0\|_{\mathrm{op}}|Ae|^2 .\]
It follows that $\|P_0\|_{\mathrm{op}}\le16\epsilon T_0$. By Lemma~\ref{volmoment}, $R\le C_n\epsilon\le C'_n(1-\frac2{\sigma_{J_2}})$, as $\sigma_{J_2}<\frac94$.
\end{proof}

\subsection{The cubic modes}
\begin{proposition}\label{third}
$R\le C_n(1-\frac3{\sigma_{J_3}})$.
\end{proposition}
\begin{proof}
Let $\epsilon=\sigma_{J_3}-3\ge0$. It suffices to consider $\epsilon$ smaller than a positive constant depending only on $n$, since $R<1$. The functions $f\in U_{J_3}$ with $\int_\Omega\nabla f=0$ and $\int_\Omega VD^2f=0$ form a space $F$ of dimension at least $J_3-N_2=d_3(n-1)+1$. By \eqref{remainder}, \eqref{weightineq} and \eqref{spectral}, each $f\in F$ satisfies
\begin{equation}\label{band3}
 2\mathcal E(f)\le\int_\Omega V|D^2f|^2\le(2+\epsilon)\mathcal E(f).
\end{equation}
For $Y=\nabla f$, both coefficients of the affine approximation in \eqref{affine2} vanish. Applying \eqref{affine2} to the gradients of Neumann solutions with data $\partial_i f$ instead, we obtain a tensor $B$, linear in $f$ and symmetric in its last two indices. With $B[z]_{ij}=\sum_k B_{ijk}z_k$ and $Q(B)=\sum_{ij}B_{ij\cdot}^tP_1B_{ij\cdot}$, the estimate for $B$ is
\begin{equation}\label{cubicfit}
 \int_\Omega V|D^2f-B[x-b_1]|^2+Q(B)\le C\epsilon\mathcal E(f).
\end{equation}

For $g_i=\partial_i f$ and $G_i=\nabla g_i$, take smooth positive approximations $w$ to $V$ as in the proof of Proposition~\ref{variance}, with $c=1$. Since $\int_\Omega g_i=0$, we can solve $-\operatorname{div}(w\nabla u_i)=g_i$ with homogeneous Neumann data and zero volume mean. Put $Y_i=\nabla u_i$ and let $P$ project onto constants in $L^2(\Omega,w\,dx)$. At $\beta=0$, omitting the first square on the right of \eqref{sqmean}, we have
\[\delta_i=\|G_i\|^2+\|PG_i\|^2-2\int_\Omega g_i^2 \ge\|G_i^\perp-2Y_i^\perp\|^2+\mathcal D_1^w(Y_i),\]
where $Z^\perp=Z-PZ$ and a superscript $w$ indicates the weight. With $A_i=(D^2u_i)_2^w$, $\|Y_i^\perp-A_i(x-b_1^w)\|^2\le\mathcal D_1^w(Y_i)$ by \eqref{affine2}. By the triangle inequality and \eqref{tracefree},
\[\int_\Omega w|G_i^\perp-2A_i(x-b_1^w)|^2+ 4\tr(A_i P_1^w A_i^t)\le C\delta_i .\]
Here, $C$ is independent of $w$ and $\Omega$. By \eqref{neubochn}, $T_1^w|A_i|^2\le\int_\Omega w^2|D^2u_i|^2\le2\int_\Omega g_i^2$. For fixed $\Omega$, $T_1^w\to T_1>0$, so we can take a common subsequence along which all $A_i$ converge on a basis of $F$. As $u_i$ depends linearly on $f$, so does $B_{ijk}=\lim 2(A_i)_{jk}$, with $B_{ijk}=B_{ikj}$.

Along this subsequence, $PG_i\to0$ because $\int_\Omega VD^2f=0$, and $\sum_i\delta_i\to\int_\Omega V|D^2f|^2-2\mathcal E(f)\le\epsilon\mathcal E(f)$ by \eqref{band3}. Summing the estimates for $G_i^\perp$ and passing to the limit in the integral and the trace, we get \eqref{cubicfit} without dividing by $T_1^w$. The constant is therefore independent of $T_1$.

Let $\Pi$ project orthogonally onto the symmetric trace-free matrices in the first two indices, so $\Pi D^2f=D^2f$. Every tensor $D$ of order three satisfies
\[T_1|D|^2=2\int_\Omega V|D[x-b_1]|^2+Q(D).\]
Taking $D=B$ and applying the reverse triangle inequality in \eqref{band3} and \eqref{cubicfit}, we get
\[\sqrt{\frac{T_1}2}\,|B|\ge\|B[x-b_1]\|_{L^2(V\,dx)} \ge(\sqrt2-C\sqrt\epsilon)\mathcal E(f)^{1/2}.\]
For $D=(I-\Pi)B$, $Q(D)\le Q(B)$ since $\Pi$ and $P_1^{1/2}$ act on different indices. Applying $I-\Pi$ to $D^2f-B[x-b_1]$ and using $(I-\Pi)D^2f=0$ in \eqref{cubicfit}, we find $T_1|(I-\Pi)B|^2\le C\epsilon\mathcal E(f)$.

Fix a unit eigenvector $e$ of $P_1$ with eigenvalue $\lambda=\|P_1\|_{\mathrm{op}}$. On tensors symmetric in the last two indices, consider the kernel of $B\mapsto((I-\Pi)B,B[e])$. Every tensor in this kernel is trace-free and invariant under both transpositions $(12)$ and $(23)$. The cubic $\sum_{ijk}B_{ijk}x_ix_jx_k$ is harmonic and independent of the coordinate along $e$. Conversely, every element of $H_3(e^\perp)$ arises uniquely in this way.

As $\dim F>d_3(n-1)$, we may choose $0\ne f\in F$ with $B$ orthogonal to the kernel. On the unit sphere of this orthogonal complement, the minimum of $|B[e]|^2+|(I-\Pi)B|^2$ is positive and independent of $e$ by rotation. Multiplication by $\lambda$, with $\lambda |B[e]|^2\le Q(B)$ and $\lambda\le T_1$, now gives
\[\lambda |B|^2\le C_n\epsilon\mathcal E(f)\le C_n\epsilon T_1|B|^2.\]
For small $\epsilon$, we have $\sqrt{\frac{T_1}2}\,|B|\ge\mathcal E(f)^{1/2}>0$, so $\frac\lambda{T_1}\le C_n\epsilon$. Applying Lemma~\ref{volmoment} at $\beta=1$ yields $R\le C_n\epsilon\le C'_n(1-\frac3{\sigma_{J_3}})$.
\end{proof}

\section{Boundary moments and the first cluster}\label{moments}

\subsection{From a coordinate function to its normal derivative}
With the origin as in \eqref{centred}, define
\[\bar x=\frac1{|\Sigma|}\int_\Sigma x\,dS,\qquad M=\int_\Sigma(x-\bar x)\otimes(x-\bar x)\,dS .\]
Let $m_1\ge\cdots\ge m_n$ be the eigenvalues of $M$ and $\|\cdot\|_\Sigma$ the $L^2(\Sigma)$ norm. For $p_e=e\cdot(x-\bar x)$, we have $\|p_e\|_\Sigma^2=e^TMe$ and $\mathcal E(p_e)=|\Omega||e|^2$. On the space of centered coordinates, the Rayleigh quotient $\mathcal R(u)=\frac{\mathcal E(u)}{\|u\|_\Sigma^2}$ has Ritz values $\frac{|\Omega|}{m_j}$ in increasing order.

\begin{proposition}
For $1\le j\le n$,
\begin{equation}\label{mbound}
 1-\frac1{\sigma_j}\le 1-\frac{m_j}{|\Omega|} \le 2\left(1-\frac1{\sigma_j}\right).
\end{equation}
Each $f\in U_j$ with $v=(\nabla f)_\Omega$ also satisfies
\begin{equation}\label{proj1}
 \mathcal E(f-p_v)\le(\sigma_j-1)\mathcal E(f).
\end{equation}
\end{proposition}
\begin{proof}
The first inequality in \eqref{mbound} also appears in \cite[Eq.~(16) and the discussion following it]{ZTL} in the equivalent form $\sigma_j\le\frac{|\Omega|}{m_j}$. We include the short argument.

In an orthonormal eigenbasis of $M$, consider the constants and the first $j$ centered coordinates. On their span, the largest Rayleigh quotient is $\frac{|\Omega|}{m_j}$, so $\sigma_j\le\frac{|\Omega|}{m_j}$. Taking $j=1$ and using $\sigma_1\ge1$, we have $M\le|\Omega|I$.

For $f\in U_j$, apply \eqref{basic} with $w=V$ and $\beta=0$ to each component of $\nabla f$. By \eqref{weightineq} and \eqref{spectral},
\[\mathcal E(f)-|\Omega||v|^2=\mathcal E(f-p_v) \le\int_\Omega V|D^2f|^2\le(\sigma_j-1)\mathcal E(f).\]
If $\sigma_j<2$, then $|\Omega||v|^2\ge(2-\sigma_j)\mathcal E(f)$, so the averages $v$ fill a $j$-plane $E$. For a unit vector $e\in E$, choose $f$ with $v=e$. Integrating $e\cdot\nabla f$ by parts and applying Cauchy--Schwarz on $\Sigma$, we find
\[|\Omega|^2=\left(\int_\Sigma p_e\,\partial_\nu f\,dS\right)^2 \le(e^TMe)\sigma_j\mathcal E(f) \le(e^TMe)\frac{\sigma_j|\Omega|}{2-\sigma_j}.\]
By min--max, $m_j\ge\min_{e\in E,\ |e|=1}e^TMe \ge\frac{(2-\sigma_j)|\Omega|}{\sigma_j}$. If $\sigma_j\ge2$, the same lower bound holds since $m_j>0$.
\end{proof}

Suppose that $\Omega$ is invariant under a group of isometries $T$ whose orthogonal parts $A$ act irreducibly on $\R^n$. As each $T$ fixes $\bar x$, we have $AMA^t=M$. Every eigenspace of $M$ is then invariant, so $M$ is scalar. If $\sigma_1<2$, the map $f\mapsto(\nabla f)_\Omega$ is injective on the first positive eigenspace by \eqref{proj1}. Its image is all of $\R^n$, since $(\nabla(f\circ T^{-1}))_\Omega=A(\nabla f)_\Omega$. The first positive eigenspace then has dimension $n$, so $\sigma_1=\cdots=\sigma_n$.

For $v\in C(\overline U)$ harmonic in a bounded Lipschitz domain $U$ and vanishing at a fixed interior point, Dahlberg \cite[Eq.~(6.1), p.~313]{DahlbergSquare} proved that $\int_{\partial U}v^2\,dS$ and $\int_U\operatorname{dist}(x,\partial U)|\nabla v|^2\,dx$ are comparable. In the trace estimate below, we keep the volume integral of $v^2$ and give the constants in terms of the radii of the two balls.

\begin{lemma}
Let $U$ be a smooth bounded convex domain with $B_s\subset U\subset B_D$, $0<s\le D$. In this lemma, write $d$ for the distance to $\partial U$. Every harmonic $v\in C^\infty(\overline U)$ satisfies
\begin{equation}\label{trace}
 \int_{\partial U}v^2\,dS \le\frac{2n}{s}\int_U v^2\,dx+ \frac{12D^2}{s^2}\int_U d|\nabla v|^2\,dx .
\end{equation}
\end{lemma}
\begin{proof}
Write $S=\int_{\partial U}v^2$ and $E=\int_U d|\nabla v|^2$. As the infimum of the affine distances to the supporting hyperplanes of $U$, $d$ is concave, so $\mu=-\Delta d$ is a nonnegative Radon measure on $U$ (see also \cite[Corollary~3.6]{Psar}). Using $|\nabla d|=1$ almost everywhere, we have
\[\Delta\left(\frac{d^2}{2}\right)=1-d\mu,\qquad \Delta(d^3)=6d-3d^2\mu .\]
Indeed, for $\psi\in C_c^\infty(U)$, one can test $-\Delta d$ against $d\psi$ and $d^2\psi$ by local smooth approximation. Near $\partial U$, $d$ is smooth with $\partial_\nu d=-1$. Integrating by parts twice, first with $d$ against $\Delta v^2=2|\nabla v|^2$ and then with $d^3$ against $\Delta|\nabla v|^2=2|D^2v|^2\ge0$, we obtain
\begin{equation}\label{muterms}
 \int_U v^2\,d\mu=S-2E,\qquad \int_U d^2|\nabla v|^2\,d\mu\le 2E .
\end{equation}

Both $v$ and $x\cdot\nabla v$ are harmonic, while $d^2$ and its gradient vanish on $\partial U$. Multiplying $1=\Delta(\frac12d^2)+d\mu$ by $v\,x\cdot\nabla v$ and integrating by parts gives
\begin{align*}
 \int_U v\,x\cdot\nabla v\,dx
 &=\int_U d\,v\,(x\cdot\nabla v)\,d\mu
   +\int_U d^2\bigl(|\nabla v|^2+\tfrac12 x\cdot\nabla|\nabla v|^2\bigr)\,dx\\
 &=\int_U d\,v\,(x\cdot\nabla v)\,d\mu
   -\tfrac{n-2}{2}\int_U d^2|\nabla v|^2\,dx
   -\int_U d\, (x\cdot\nabla d)|\nabla v|^2\,dx .
\end{align*}
By Cauchy--Schwarz and \eqref{muterms}, the integral against $\mu$ is at most $D\sqrt{2SE}$. The other two terms sum to at most $DE$ since $n\ge2$. Integrating $\operatorname{div}(xv^2)$ and using $x\cdot\nu\ge s$, we obtain
\[sS\le n\int_U v^2\,dx+2D\sqrt{2SE}+2DE.\]
With $2D\sqrt{2SE}\le\frac{sS}{2}+\frac{4D^2}{s}E$, the coefficient of $E$ after division by $\frac{s}{2}$ is $\frac{8D^2}{s^2}+\frac{4D}{s}\le\frac{12D^2}{s^2}$.
\end{proof}

\begin{proposition}
For the extension in Lemma~\ref{extension} and every unit vector $e$,
\begin{equation}\label{normalineq}
 |\Omega|-e^TMe\le\int_\Omega D^2\varphi(e,e)\,dx \le\frac{C_n}{a}\bigl(|\Omega|-e^TMe\bigr).
\end{equation}
\end{proposition}
\begin{proof}
On $\Sigma$, $\partial_e\varphi=(\nu-x)\cdot e$ and $\partial_\nu p_e=\nu\cdot e$. Integrating by parts and using $\int_\Sigma p_e\,\partial_\nu p_e=|\Omega|$, we get
\begin{equation}\label{normalid}
 \int_\Omega D^2\varphi(e,e)=\int_\Sigma(\nu\cdot e)^2-|\Omega| =|\Omega|-e^TMe+\|\partial_\nu p_e-p_e\|_\Sigma^2 .
\end{equation}
Following Serres \cite[proof of Theorem~4, p.~5979]{Serres}, we consider the component along $e$ of the vector Neumann problem. As $\int_\Sigma p_e=0$, there is a unique solution of
\[\Delta u=0\quad\text{in }\Omega,\qquad \partial_\nu u=p_e\quad\text{on }\Sigma,\qquad u_\Omega=0.\]
By Green's formula, $\int_\Omega e\cdot\nabla u=\int_\Sigma p_e\partial_\nu u=e^TMe=\|\partial_\nu u\|_\Sigma^2$. Expanding the square and using \eqref{weightineq}, we have
\[|\Omega|-e^TMe =\int_\Omega|\nabla u-e|^2+\mathcal Q(u) \ge\int_\Omega|\nabla u-e|^2+\tfrac12\int_\Omega d|D^2u|^2.\]
By \eqref{collapse}, we can take $s=a$ and $D=\sqrt{1-R^2}\le\sqrt{2a}$ in \eqref{trace}. Applying it to the harmonic components of $\nabla u-e$, we get $\|\nabla u-e\|_\Sigma^2\le\frac{C_n}a(|\Omega|-e^TMe)$. On $\Sigma$, $(\nabla u-e)\cdot\nu=p_e-\partial_\nu p_e$, so the upper bound follows from \eqref{normalid}.
\end{proof}

\subsection{Distance to the ball and sharp upper bounds}
\begin{proposition}
For every $\Omega$ with $\kappa_i\ge1$, one has
\begin{equation}\label{fullstable}
 R\asymp_n 1-\frac{m_n}{|\Omega|}\asymp_n 1-\frac1{\sigma_n} \asymp_n 1-\frac1{\sigma_1}+\frac{m_1-m_n}{|\Omega|}.
\end{equation}
In particular, $R\le C_n\left(\sigma_1-1+\frac{m_1-m_n}{m_n}\right)$. When $M$ is scalar, we have $R\asymp_n 1-\frac1{\sigma_1}$.
\end{proposition}
\begin{proof}
In proving $R\le C_n(1-\frac{m_n}{|\Omega|})$, we may assume $m_n\ge\frac12|\Omega|$, since $R<1$. Choose a direction of width at most $(n+1)a$ as in Lemma~\ref{geometry}. The centered coordinate in that direction has absolute value at most $(n+1)a$, so
\[\frac{|\Omega|}{2}\le m_n\le(n+1)^2a^2|\Sigma|\le n(n+1)^2a|\Omega|.\]
Thus $a\ge c_n$. Summing \eqref{normalineq} over an orthonormal basis and integrating $\Delta\varphi$ by parts with $\partial_\nu\varphi=(\nu-x)\cdot\nu=h_C(\nu)$, we obtain
\[\int_\Sigma h_C(\nu)\,dS\le C_n(n|\Omega|-\tr M).\]
For a unit vector $e$ with $Re\in C$, the segment $[0,Re]\subset C$ has support function $R(e\cdot\nu)_+\le h_C(\nu)$. Since $|x|\le1$ and $\int_\Sigma e\cdot\nu=0$,
\[|\Omega|=\int_\Sigma(e\cdot x)(e\cdot\nu)\,dS \le\int_\Sigma|e\cdot\nu|\,dS=2\int_\Sigma(e\cdot\nu)_+\,dS .\]
Multiplication by $R$ gives $R|\Omega|\le C_n(n|\Omega|-\tr M)\le C_n n(|\Omega|-m_n)$.

Let $B_s$ have the same volume as $\Omega$, so $s\ge1-R$. By Brock's estimate \cite[Theorem~3]{Brock} and $\sigma_j\ge1$,
\[1-\frac1{\sigma_n}\le\sum_{j=1}^n\left(1-\frac1{\sigma_j}\right) \le n(1-s)\le nR .\]
One may also use the product estimate of Henrot, Philippin and Safoui \cite[Theorem~1.5]{HPS} for convex domains (see also \cite[Section~5]{HPS} for the planar argument). Zhang, Tang and Li \cite[Theorem~1.1]{ZTL} extended the estimate to bounded Lipschitz domains in dimensions $n\ge3$. In the notation of \cite{HPS}, $p_{j+1}=\sigma_j\ge1$ for $j\ge1$, so
\begin{equation}\label{product}
 1+\sum_{j=1}^n(\sigma_j-1)\le\prod_{j=1}^n\sigma_j \le\frac{\omega_n}{|\Omega|}\le(1-R)^{-n}.
\end{equation}
Bounding $\sigma_n$ by the product gives $1-\frac1{\sigma_n}\le1-(1-R)^n$. For \eqref{fullstable}, apply \eqref{mbound} at $j=n,1$ and write $|\Omega|-m_n=(|\Omega|-m_1)+(m_1-m_n)$. Here $m_n\le|\Omega|$, with $m_n=m_1$ if $M$ is scalar.
\end{proof}

At the last $k$ indices of the first cluster, we compare $C$ with a disk $\overline B_R\cap E$ in a $k$-plane $E$. Its support function is $R|P_E\theta|$, where $P_E$ projects orthogonally onto $E$.

\begin{proposition}\label{block}
Suppose $1\le k\le n$ and $R>0$. Let $E$ be spanned by orthonormal eigenvectors for the $k$ smallest eigenvalues of $M$. With the centering in \eqref{centred},
\begin{equation}\label{blke}
 \frac{|\Omega|}{kR}\sum_{j=n-k+1}^n\left(1-\frac1{\sigma_j}\right) +c_n d_H(R^{-1}C,\overline B_1\cap E)^{n+2} \le \frac{\omega_k\omega_{n-1}}{\omega_{k-1}}.
\end{equation}
The constant on the right is optimal. If $R\to 0^+$ and the quotient in \eqref{bestindividual} approaches its upper limit, then $d_H(R^{-1}C,\overline B_1\cap E)\to 0$.
\end{proposition}
\begin{proof}
Summing \eqref{mbound} over the last $k$ indices and applying \eqref{normalid} to the corresponding eigenvectors, we have
\[|\Omega|\sum_{j=n-k+1}^n\left(1-\frac1{\sigma_j}\right) \le \int_\Sigma P_E\nu\cdot(\nu-x)\,dS =\int_{S^{n-1}} P_E\theta\cdot X_C(\theta)\det dX_\Omega(\theta)\,d\theta .\]
The integrand is at most $R|P_E\theta|$ because $|X_C|\le R$ and $0<\det dX_\Omega\le1$. For fixed $\theta$, the integral of $|e\cdot\theta|$ over the unit sphere in $E$ is $2\omega_{k-1}|P_E\theta|$, by projection onto the equatorial disk and with counting measure for $k=1$. Integrating first in $\theta$ over $S^{n-1}$, one gets $2\omega_{n-1}$ for each $e$. Hence
\begin{equation}\label{projavg}
 \int_{S^{n-1}}|P_E\theta|\,d\theta =\frac{k\omega_k\omega_{n-1}}{\omega_{k-1}}.
\end{equation}

Where $P_E\theta\ne0$, write $v=\frac{P_E\theta}{|P_E\theta|}$, $u=\frac{X_C(\theta)}R$ and $J=\det dX_\Omega(\theta)$. As $|u|\le1$ and $0<J\le1$,
\[1-Jv\cdot u\ge\min\{1,1-v\cdot u\}\ge\tfrac14|v-u|^2 \ge\tfrac14\bigl(|P_E\theta|-\frac{h_C(\theta)}R\bigr)^2 ,\]
where we projected onto $\theta$ in the last step. Subtracting the first term on the left of \eqref{blke} from the right, we are left with at least
\[\frac1{4k}\int_{S^{n-1}}|P_E\theta| \left(|P_E\theta|-\frac{h_C(\theta)}{R}\right)^2\,d\theta .\]
The support functions of $\overline B_1\cap E$ and $R^{-1}C$ in parentheses are $1$-Lipschitz and take values in $[0,1]$. If their maximum absolute difference is $\tau>0$, they differ by at least $\frac\tau2$ on a cap of geodesic radius $s=\frac\tau4$ centered at a maximizer.

Even if $P_E\theta$ vanishes at the center, we may move a distance at most $\frac s2$ towards the nearer of $\pm e$, for a fixed unit $e\in E$, until $|e\cdot\theta|\ge\sin\frac s2$. On the cap of radius $\frac s8$ about this new point, $|P_E\theta|\ge cs$. Integrating there gives a lower bound $c_n s^{n-1}s\tau^2=c'_n\tau^{n+2}$, as required in \eqref{blke} with $\tau=d_H(R^{-1}C,\overline B_1\cap E)$.

Each term in the sum over $j$ in \eqref{blke} is at least $\frac{\sigma_{n-k+1}-1}{\sigma_{n-k+1}}$. As $R\to0^+$, $|\Omega|\to\omega_n$ and $\sigma_{n-k+1}\to1$ by \eqref{product}, so we have the upper bound in \eqref{bestindividual}. Along any sequence attaining it, the first term in \eqref{blke} converges to the right hand side, and hence $\tau\to0$. We construct such sequences in Section~\ref{scales}.
\end{proof}

\subsection{The partial Legendre transform and the curvature bound}
Assume $1\le\kappa_i\le K$ with $K>1$, and take $\varphi$ and $L=1-\frac1K$ as in Lemma~\ref{extension}, so $a\ge\frac1K$. Given an $r$-plane $E$, $1\le r<n$, write $k=n-r$ and denote the orthogonal projections onto $E$ and $E^\perp$ by $P_E$ and $P_\perp$. In estimating $\int_\Omega\tr_E D^2\varphi$, we keep the $E$-coordinate fixed and change variables by
\begin{equation}
 \Psi(x)=(z,q)=\bigl(P_E x,P_\perp(x+\nabla \varphi(x))\bigr).
\end{equation}
For $x=z+y$, $y\in E^\perp$, the new coordinate $q$ is the $y$-gradient of $\frac12|x|^2+\varphi(x)$ at fixed $z$, as in the partial Legendre transform \cite[Eq.~(2.8)]{GuanPhong}. On $\Sigma$, $q=P_\perp\nu(x)$ since $x+\nabla\varphi(x)=\nu(x)$.

\begin{lemma}\label{transverse}
The map $\Psi$ is bi-Lipschitz on $\R^n$. At fixed $q\in E^\perp$, consider the section $D_q=\{z\in E\mid(z,q)\in\Psi(\Omega)\}$ and the vector field $G_q(z)=P_E\nabla\varphi(\Psi^{-1}(z,q))$ on $E$. For almost every $q$, $D_zG_q$ is symmetric and positive semidefinite almost everywhere in $z$, and
\begin{equation}\label{partialbound}
 \int_\Omega\tr_E D^2\varphi\,dx\ge K^{-k}\int_{E^\perp}\int_{D_q} \operatorname{div}_zG_q\,dz\,dq .
\end{equation}
Here $\tr_E H=\sum_{i=1}^r H(e_i,e_i)$ for any orthonormal basis $(e_i)$ of $E$.
\end{lemma}
\begin{proof}
The inverse at $(z,q)$ is $z+y$, where $y$ minimizes the strictly convex coercive function $\frac12|y|^2+\varphi(z+y)-q\cdot y$ on $E^\perp$. For two minimizers, subtract the equations $y_i+P_\perp\nabla\varphi(z_i+y_i)=q_i$ and pair with $y_1-y_2$. Since $P_\perp\nabla\varphi(z+y)$ is monotone in $y$ and $(K-1)$-Lipschitz in $z$, we obtain
\[|y_1-y_2|\le |q_1-q_2|+(K-1)|z_1-z_2|.\]
Thus $\Psi^{-1}$ is Lipschitz, as is $\Psi$ by the bound on $\nabla\varphi$.

Write $H=D^2\varphi=(H_{ij})_{i,j=1,2}$ in blocks relative to $E\oplus E^\perp$. Almost everywhere,
\[
 D\Psi=\begin{pmatrix} I&0\\H_{21}&I+H_{22}\end{pmatrix},\qquad
 1\le\det D\Psi=\det(I+H_{22})\le K^k .
\]
At points of differentiability of $\Psi$ and its inverse, $D_zy=-(I+H_{22})^{-1}H_{21}$ at fixed $q$. The matrix $D_zG_q=H_{11}-H_{12}(I+H_{22})^{-1}H_{21}$ is symmetric. Completing the square in $\zeta$ gives, for $\xi\in E$,
\[\langle D_zG_q\,\xi,\xi\rangle =\min_{\zeta\in E^\perp}\bigl\{H(\xi+\zeta,\xi+\zeta)+|\zeta|^2\bigr\}.\]
The minimum lies between $0$ and $H(\xi,\xi)$, the value at $\zeta=0$. Both $\Psi$ and $\Psi^{-1}$ preserve null sets, so $0\le D_zG_q\le H_{11}$ almost everywhere in $z$ for almost every $q$ by Fubini. Taking traces and using $dx\ge K^{-k}\,dz\,dq$ proves \eqref{partialbound}.
\end{proof}

Suppose the moments on $E$ satisfy
\begin{equation}\label{strongmom}
 e^TMe\ge\frac{|\Omega|}{2}\qquad(e\in E,\ |e|=1).
\end{equation}
Since $R\le L$, we have $L(1-\sqrt{1-|q|^2})\le L|q|^2\le\frac{R^2}{4L}$ whenever $|q|\le\frac R{2L}$.

\begin{lemma}
Assume $R>0$ and \eqref{strongmom}. There is $\gamma_n>0$ such that for almost every $|q|<\gamma_n \frac RL$,
\begin{equation}\label{sliceest}
 \int_{D_q}\operatorname{div}_zG_q\,dz \ge c_n a^{(r-1)/2} \frac{R^2}{L} .
\end{equation}
\end{lemma}
\begin{proof}
Put $z_0=P_E\bar x$. For a unit vector $\eta\in E$, the function $s=(x-\bar x)\cdot\eta$ on $\Sigma$ has mean zero and satisfies $|s|\le2\sqrt{2a}$ by \eqref{collapse}. Write $[-b_-,b_+]$ for its range. Averaging $(s+b_-)(b_+-s)\ge0$ over $\Sigma$ and using \eqref{strongmom} and $a|\Sigma|\le n|\Omega|$ gives
\[b_- b_+\ge\frac{\eta^TM\eta}{|\Sigma|}\ge\frac{a}{2n}.\]
Since $b_-\le2\sqrt{2a}$, $b_+\ge c_n\sqrt a$ uniformly in $\eta$.

Consider a boundary point $(z,q)$ of $\Psi(\Omega)$ with $|q|<1$. At $x=\Psi^{-1}(z,q)\in\Sigma$, write $\nu(x)=\rho\eta+q$ with $\rho=\sqrt{1-|q|^2}$ and a unit vector $\eta\in E$. Choose $x_+\in\Sigma$ attaining $b_+$ in this direction. From $(x-x_+)\cdot\nu(x)\ge0$, we obtain
\[(z-z_0)\cdot\eta\ge b_+-\rho^{-1}|q|\diam\Omega\ge c_n\sqrt a\]
for $|q|\le\gamma_n$ small enough, as $\diam\Omega\le2\sqrt{2a}$ by \eqref{collapse}. We also have $|z-z_0|\le2\sqrt{2a}$. Taking $\gamma_n\le\frac12$ and using $G_q(z)\cdot\eta=X_C(\nu(x))\cdot\eta$ in \eqref{touch}, we get
\begin{equation}\label{positivecap}
 G_q(z)\cdot\eta\ge \frac{R^2}{2L}-L(1-\rho)\ge \frac{R^2}{4L} \qquad(|q|<\gamma_n \frac RL).
\end{equation}

The centroid $\bar x$ belongs to $\Omega$, since no supporting hyperplane contains all of $\Sigma$. On $\overline\Omega\cap\{P_Ex=z_0\}$, the function $\frac12|x|^2+\varphi(x)$ has derivative $(\bar x-x)\cdot\nu(x)<0$ towards $\bar x$ at each boundary point of the section. At its minimum, $x$ is therefore interior and $P_\perp(x+\nabla\varphi(x))=0$, i.e., $(z_0,0)\in\Psi(\Omega)$. By the lower bound on $(z-z_0)\cdot\eta$, the boundary of $\Psi(\Omega)$ misses the cylinder
\[|z-z_0|<b,\qquad |q|<\gamma_n \frac RL,\qquad b=c_n\sqrt a\]
for sufficiently small $c_n$. Being connected and containing $(z_0,0)$, this cylinder lies in $\Psi(\Omega)$.

For such a $q$ satisfying Lemma~\ref{transverse}, let $m$ be the average of $G_q$ over $B_b^E(z_0)\subset D_q$. Along each unit direction $v\in E$, we use only the segment from $z_0$ to the first exit point $z_v$, where
\[s(v)=\inf\{s>0\mid z_0+sv\notin D_q\},\qquad z_v=z_0+s(v)v.\]
The exit time is lower semicontinuous because compact initial segments stay in $D_q$ under small rotations. At $(z_v,q)\in\partial\Psi(\Omega)$, $b\le s(v)\le2\sqrt{2a}$ and $s(v)v\cdot\eta\ge c_n\sqrt a$, so $v\cdot\eta\ge c'_n>0$. If $m\ne0$, restrict $v$ to the cap $\left|v+\frac{m}{|m|}\right|<\frac{c'_n}{2}$. There, $\frac{m}{|m|}\cdot\eta\le\frac{c'_n}{2}-v\cdot\eta<0$. If $m=0$, take all directions. In either case, $|G_q(z_v)-m|\ge\frac{R^2}{4L}$ by \eqref{positivecap} on a set of directions of measure bounded below in terms of $n$ (counting measure for $r=1$).

Along almost every such ray, the Lipschitz field $G_q$ has derivative of norm at most $\|D_zG_q\|_{\mathrm{op}}\le\operatorname{div}_zG_q$ almost everywhere. Integrating from $t\in(\frac b2,b)$ to the first exit, we get
\[\frac{R^2}{4L}\le |G_q(z_0+tv)-m|+ \int_t^{s(v)}\operatorname{div}_zG_q(z_0+uv)\,du .\]
In polar coordinates, the Jacobian is at least $(\frac b2)^{r-1}$ on these segments. Average over $\frac b2<t<b$ and integrate over the chosen directions. The first term has a further factor $\frac2b$ from the average, while in the second we may integrate over all of $D_q$ since $\operatorname{div}_zG_q\ge0$ almost everywhere. Thus
\[\frac{R^2}{L}\le C_n b^{-r}\int_{B_b^E(z_0)}|G_q-m|\,dz+ C_n b^{1-r}\int_{D_q}\operatorname{div}_zG_q\,dz .\]
On the ball $B_b^E(z_0)$ of diameter $2b$, we apply the $L^1$ Poincar\'e inequality \cite[Theorem~3.2]{AD} componentwise to bound the first integral by $C_n b\int_{B_b^E(z_0)}|D_zG_q|\,dz$. Multiplying by $b^{r-1}$ and using $|D_zG_q|\le\operatorname{div}_zG_q$ gives
\[\int_{D_q}\operatorname{div}_zG_q\,dz\ge c_n b^{r-1}\frac{R^2}{L}.\]
Substituting $b=c_n\sqrt a$ proves \eqref{sliceest}.
\end{proof}

\begin{proof}[Proof of the estimate in Theorem~\ref{mainone}.]
Put $k=n-r$. We can assume $R>0$. If $\sigma_r\ge\frac43$, then by $R\le L$ and $a\ge\frac1K$,
\[\frac{K^{-k}R^{k+2}}{a^{k/2}L^{k+1}}\le1\le4\left(1-\frac1{\sigma_r}\right).\]
For $\sigma_r<\frac43$, $m_r\ge\frac12|\Omega|$ by \eqref{mbound}, so we may take $E$ spanned by orthonormal eigenvectors for $m_1,\ldots,m_r$ in \eqref{strongmom}. We integrate \eqref{sliceest} over $|q|<\gamma_n\frac RL$ in \eqref{partialbound}. For the upper bound, we sum \eqref{normalineq} over the same eigenvectors and use \eqref{mbound}. In this way,
\[c_n K^{-k}a^{(r-1)/2}\frac{R^{k+2}}{L^{k+1}} \le \int_\Omega\tr_E D^2\varphi\,dx \le C_n\frac{|\Omega|}{a}\left(1-\frac1{\sigma_r}\right).\]
After division by $a^{(r-1)/2}$, the volume factor is $\frac{|\Omega|}{a^{(r+1)/2}}\le C_n a^{k/2}$ by \eqref{collapse}. In both cases, substituting $K^kL^{k+1}=\frac{(K-1)^{k+1}}{K}$ gives \eqref{sharpK}.
\end{proof}

\section{Splitting of the spherical eigenvalues}

\subsection{Projection onto one cluster}
On the unit sphere, $\partial_\nu p=\ell p$ for $p\in H_\ell(\R^n)$ and $\sum_i\kappa_i=n-1$. We use the $L^2(S^{n-1})$ inner product on $H_\ell(\R^n)$ and deform $B_1$ by $x\mapsto x+tV_0(x)$ with a smooth field satisfying $V_0(v)\cdot v=-h_C(v)$. By \cite[Theorem~E.1]{DKL}, the derivatives at zero of the branches through $\ell$ are the eigenvalues of the form
\begin{equation}\label{firstform}
 B_{\ell,C}(p,q)=\int_{S^{n-1}}h_C \bigl(\ell(\ell+n-1)pq-\nabla_S p\cdot\nabla_S q\bigr)\,dv .
\end{equation}
We number the eigenvalues $\lambda_i(B_{\ell,C})$ in increasing order. Since the profile $\frac{h_C}R$ may vary with $R$, we estimate the error directly by projecting the traces of harmonic polynomials on $\Sigma$.
\begin{lemma}
In the coordinates of \eqref{centred}, the radial function $r$ of $\Sigma$ satisfies, for $R\le\frac14$,
\begin{equation}\label{radbounds}
 1-R\le r\le1,\qquad |\nabla_{S}r|\le 2R,\qquad r(v)=1-h_C(v)+O(R^2).
\end{equation}
If $R$ is sufficiently small, then for every $j\ge1$,
\begin{equation}\label{specclose}
 (1-C_nR)\sigma_j(B_1)\le\sigma_j(\Omega) \le (1+C_nR)\sigma_j(B_1).
\end{equation}
\end{lemma}
\begin{proof}
At $r(v)v$, the normal $\theta$ satisfies $|\theta-rv|\le R$ by \eqref{normalerror}. Its radial component is at least $r-R\ge1-2R$ and its tangential component has length at most $R$. Solving $\theta\cdot(r\xi+\partial_\xi r\,v)=0$ for $\partial_\xi r$ with $\xi\perp v$, we get
\[\nabla_S r=-r\,\frac{\theta-(\theta\cdot v)v}{\theta\cdot v},\qquad |\nabla_S r|\le \frac{R}{1-2R}\le2R .\]
Since $|\theta-v|\le2R$, $1-\theta\cdot v=\frac12|\theta-v|^2\le2R^2$ and $|h_C(\theta)-h_C(v)|\le R|\theta-v|\le2R^2$. Inserting these bounds in $r=\frac{1-h_C(\theta)}{\theta\cdot v}$ gives \eqref{radbounds}.

Extend the parametrization radially by $\Phi(sv)=sr(v)v$ for $0\le s\le1$. For $s>0$, the derivative of $\Phi$ and the density $J(v)$ in $dS=J(v)\,dv$ satisfy
\[D\Phi-I=(r-1)I+v\otimes\nabla_{S}r,\qquad J(v)=r^{n-1}\sqrt{1+\frac{|\nabla_{S}r|^2}{r^2}}.\]
By integration along line segments, split at zero if necessary, $\operatorname{Lip}(\Phi-I)\le3R<1$, so $\Phi$ is bi-Lipschitz. On pulling the integrals back to $B_1$, we multiply the volume element by $|\det D\Phi|$ and transform gradients by $(D\Phi)^{-T}$. Since $D\Phi$ and $(D\Phi)^{-T}$ are both $I+O_n(R)$ and $J=1+O_n(R)$, the energy and squared boundary norm change by relative errors of order $R$. We obtain \eqref{specclose} by min--max on $(j+1)$-dimensional spaces containing the constants.
\end{proof}

\begin{proposition}
Uniformly for $1\le i\le d_\ell(n)$ and sufficiently small $R$,
\begin{equation}\label{splitting}
 \sigma_{N_{\ell-1}+i}=\ell+\lambda_i(B_{\ell,C})+O_{n,\ell}(R^2).
\end{equation}
If $\overline w(C)$ is the spherical average of $h_C(v)+h_C(-v)$, then
\begin{equation}\label{traceformula}
 \sum_{j=N_{\ell-1}+1}^{N_\ell}(\sigma_j-\ell) =\frac{\ell d_\ell(n)}2\,\overline w(C)+O_{n,\ell}(R^2).
\end{equation}
\end{proposition}
\begin{proof}
Write $\|p\|=\|p\|_{L^2(S^{n-1})}$ for $p\in H_\ell(\R^n)$. By Euler's identity, the residual on $\Sigma$ is $\partial_\nu p-\ell p=(\nu-x)\cdot\nabla p$. On this finite-dimensional space, $\sup_{B_1}|\nabla p|\le C_{n,\ell}\|p\|$, so by \eqref{normalerror} and \eqref{collapse}, $\|\partial_\nu p-\ell p\|_\Sigma\le R|\Sigma|^{1/2}\sup_{B_1}|\nabla p| \le C_{n,\ell}R\|p\|$. Consider the orthogonal projection
\[\Pi_\ell u=\sum_{j=N_{\ell-1}+1}^{N_\ell} \left(\int_\Sigma u f_j\,dS\right) f_j .\]
In $\Omega$, the same sum represents the harmonic extension. By Green's formula,
\[\int_\Sigma(\partial_\nu p-\ell p) f_j\,dS =(\sigma_j-\ell)\int_\Sigma p f_j\,dS .\]
For small $R$, every eigenvalue outside the cluster, including $\sigma_0$, satisfies $|\sigma_j-\ell|\ge\frac12$ by \eqref{specclose}. Multiplying the squared coefficients of the residual by $\frac{1+\sigma_j}{(\sigma_j-\ell)^2}\le C_\ell$ and summing over these indices, we find
\begin{equation}\label{leakage}
 \|(I-\Pi_\ell)p\|_\Sigma^2+\mathcal E((I-\Pi_\ell)p) \le C_\ell\|\partial_\nu p-\ell p\|_\Sigma^2 \le C_{n,\ell}R^2\|p\|^2.
\end{equation}
By \eqref{radbounds}, $\|p\|_\Sigma^2=(1+O_{n,\ell}(R))\|p\|^2$, so $\|\Pi_\ell p\|_\Sigma^2\ge\frac12\|p\|^2$ for small $R$. The map $\Pi_\ell$ is then an isomorphism from $H_\ell(\R^n)$ onto the span of the $d_\ell(n)$ eigenfunctions in the cluster.

Since $\partial_\nu(\Pi_\ell p)$ belongs to the cluster, the remainder $w=(I-\Pi_\ell)p$ satisfies $\int_\Omega\nabla w\cdot\nabla\Pi_\ell p=\int_\Sigma w\,\partial_\nu(\Pi_\ell p)=0$. For $p\ne0$,
\[\mathcal R(p)-\mathcal R(\Pi_\ell p) =\frac{\mathcal E(w)-\mathcal R(\Pi_\ell p)\|w\|_\Sigma^2}{\|p\|_\Sigma^2} =O_{n,\ell}(R^2)\]
by \eqref{leakage}, as $\mathcal R(\Pi_\ell p)$ stays bounded.

In polar coordinates, the radial factors in the energy and the squared boundary norm are $\frac{r^{n+2\ell-2}}{n+2\ell-2}$ and $r^{2\ell}J$, respectively. Substituting $r=1-h_C+O(R^2)$ and $J=1-(n-1)h_C+O_n(R^2)$ from \eqref{radbounds} and integrating on $S^{n-1}$, we find
\begin{align*}
 \mathcal E(p)&=\ell\|p\|^2-\int h_C
       \bigl(\ell^2p^2+|\nabla_{S}p|^2\bigr)\,dv+O_{n,\ell}(R^2)\|p\|^2,\\
 \|p\|_\Sigma^2&=\|p\|^2-(n-1+2\ell)\int h_Cp^2\,dv
       +O_{n,\ell}(R^2)\|p\|^2 .
\end{align*}
In $\mathcal E(p)-\ell\|p\|_\Sigma^2$, the coefficient of $h_Cp^2$ under the integral is $\ell(n-1+2\ell)-\ell^2=\ell(n+\ell-1)$. The form $B_{\ell,C}$ has norm $O_{n,\ell}(R)$, so replacing $\|p\|_\Sigma^2$ by $\|p\|^2$ in its quotient changes the result by $O_{n,\ell}(R^2)$. For $p\ne0$, we conclude that
\[\mathcal R(\Pi_\ell p)=\ell+\frac{B_{\ell,C}(p,p)}{\|p\|^2} +O_{n,\ell}(R^2).\]
We now obtain \eqref{splitting} by min--max, since the error is uniform in $p$.

Schroeder, Alhejaili and Kao \cite[Proposition~5.1]{SAK} computed the trace of the first variation matrix. For $n\ge4$, see also Tan and Viator \cite[Lemma~4.2]{TV}. For an orthonormal basis $(p_i)$ of $H_\ell(\R^n)$, the sums $\sum_i p_i^2$ and $\sum_i|\nabla_S p_i|^2$ are independent of the basis. Both are therefore constant on the sphere by rotation, with integrals $d_\ell(n)$ and $\ell(\ell+n-2)d_\ell(n)$, respectively. Summing \eqref{firstform} for the velocity $-h_C$ gives
\[\tr B_{\ell,C}=\frac{\ell d_\ell(n)}{|S^{n-1}|}\int_{S^{n-1}}h_C\,dv =\frac{\ell d_\ell(n)}{2}\,\overline w(C).\]
Upon summing \eqref{splitting} over $i$, we obtain \eqref{traceformula}.
\end{proof}

With $\ell=1$ and the orthonormal basis $\frac{v_i}{\sqrt{\omega_n}}$, we recover the matrix of Al Sayed et al.\ \cite[p.~719]{AS} for normal velocity $-h_C$, namely
\[B_{1,C}=\omega_n^{-1}\int_{S^{n-1}} h_C(v)\bigl((n+1)v\otimes v-I\bigr)\,dv.\]
In the rest of this subsection, we take $R$ sufficiently small in terms of $n$. Some of the shifts $\sigma_j-1$ in Section~\ref{scales} are $o(R^2)$, so we retain the residual in the Rayleigh quotient estimate. For $e\ne0$, set $u=p_e$. Subtracting the boundary mean from $e\cdot x$ leaves the energy unchanged and reduces the squared boundary norm by $|\Sigma|(e\cdot\bar x)^2=O_n(R^2)|e|^2$, since $\int_\Sigma\nu=0$ and $|\nu-x|\le R$. By the estimate following \eqref{leakage} with $\ell=1$, we have $\|\Pi_1u\|_\Sigma^2=\|\Pi_1(e\cdot x)\|_\Sigma^2\ge\frac{\omega_n}{2}|e|^2$. The two Rayleigh quotients satisfy
\begin{equation}\label{ritzerr}
 0\le \mathcal R(u)-\mathcal R(\Pi_1 u)\le \frac{\|\partial_\nu u-u\|_\Sigma^2}{\|u\|_\Sigma^2}.
\end{equation}
Indeed, as $\int_\Sigma u=0$, we can write $u=\sum_{i\ge1}b_i f_i$ on $\Sigma$, so
\[\|u\|_\Sigma^2\bigl(\mathcal R(u)-\mathcal R(\Pi_1 u)\bigr) =\sum_{i>n}\bigl(\sigma_i-\mathcal R(\Pi_1 u)\bigr)b_i^2.\]
For $i>n$, $1\le\mathcal R(\Pi_1 u)\le\sigma_n<2\le\sigma_i$ by \eqref{specclose} and Theorem~\ref{levels}. Each coefficient on the right lies between zero and $\sigma_i-1\le(\sigma_i-1)^2$. Summing against $b_i^2$ and adding the first $n$ terms to the upper bound proves \eqref{ritzerr}.

The residual is $(\nu-x)\cdot e$ minus its boundary mean, so its norm is at most $|\Sigma|^{1/2}R|e|$. The map $e\mapsto\Pi_1p_e$ is an isomorphism from $\R^n$ onto $U_n$. For $1\le j\le n$, the first estimate below follows by applying the min--max principle to \eqref{ritzerr}. The second follows from \eqref{traceformula} with $\ell=1$.
\begin{equation}
 0\le\frac{|\Omega|}{m_j}-\sigma_j\le C_n R^2,\qquad \sum_{j=1}^n(\sigma_j-1)=\tfrac n2\overline w(C)+O_n(R^2).
\end{equation}
As $\overline w(C)\le2R$, the sum is at most $nR+O_n(R^2)$, also obtained by expanding \eqref{product}. Concentric balls attain the coefficient $n$.

Given $f\in U_j$, $j\le n$, choose $e$ with $\Pi_1p_e=f$. By \eqref{radbounds} and \eqref{leakage}, $\|f\|_\Sigma^2=(\omega_n+O_n(R))|e|^2$. The average $v=(\nabla f)_\Omega$ is the best constant approximation to $\nabla f$ in $L^2(\Omega)$, so $w=f-p_v$ satisfies $\mathcal E(w)\le\mathcal E(f-p_e)\le C_nR^2\|f\|_\Sigma^2$. By \eqref{proj1}, we also have $\mathcal E(w)\le(\sigma_j-1)\sigma_n\|f\|_\Sigma^2$.

Since $\int_\Sigma w=0$ and $\sigma_1\ge1$, $\|w\|_\Sigma^2\le\mathcal E(w)$. Integrating $\operatorname{div}(xw^2)$ over $\Omega\subset B_1$ gives
\[n\|w\|_{L^2(\Omega)}^2\le\|w\|_\Sigma^2+ 2\|w\|_{L^2(\Omega)}\mathcal E(w)^{1/2}.\]
Estimating the mixed term by $\frac n2\|w\|_{L^2(\Omega)}^2+\frac2n\mathcal E(w)$ and taking the smaller bound for $\mathcal E(w)$, with $\sigma_n=1+O_n(R)$, we obtain
\[\|f-p_v\|_{H^1(\Omega)}^2+\|f-p_v\|_\Sigma^2 \le C_n\min\{\sigma_j-1,R^2\}\|f\|_\Sigma^2.\]

\subsection{Comparison between different degrees}
Each derivative of order $\ell-1$ of a polynomial $p\in H_\ell(\R^n)$ is linear. Write $p_I=\partial_{i_1}\cdots\partial_{i_{\ell-1}}p$ for $I\in\{1,\ldots,n\}^{\ell-1}$, with $p_I=p$ if $\ell=1$. In \eqref{firstform}, we now allow any nonempty compact convex set $D$ in place of $C$, even a segment. Translating $D$ adds a linear term to $h_D$ whose integral against the even factor is zero.

\begin{proposition}
The forms $B_{\ell,D}$ are nonnegative, and
\begin{equation}\label{comparison}
 B_{\ell,D}(p,p)\asymp_{n,\ell} \sum_{|I|=\ell-1} B_{1,D}(p_I,p_I).
\end{equation}
Put $D-D=\{x-y\mid x,y\in D\}$. Then $p\in\ker B_{\ell,D}$ if and only if $\partial_e p=0$ for all $e\in\spanof(D-D)$. For $0\le s<n$ and $d_\ell(s)<i\le d_\ell(s+1)$,
\begin{equation}\label{ordered}
 \lambda_i(B_{\ell,D})\asymp_{n,\ell}\lambda_{s+1}(B_{1,D}).
\end{equation}
\end{proposition}
\begin{proof}
Assume first that $h=h_D$ is smooth off the origin. Integrating by parts on the sphere and using $\Delta_S p=-\ell(\ell+n-2)p$ in \eqref{firstform}, we obtain
\begin{equation}\label{flux}
 B_{\ell,D}(p,p)=\int_{S^{n-1}}p\,\nabla h\cdot\nabla p\,dv .
\end{equation}
Here $\nabla h=hv+\nabla_S h$ and $v\cdot\nabla p=\ell p$. The vector field $(\nabla h\cdot\nabla p)\nabla p$ has flux $\ell B_{\ell,D}(p,p)$ through $S^{n-1}$ and flux $O(\epsilon^{n+2\ell-3})$ through $\partial B_\epsilon$. Integrate the divergence over $B_1\setminus\overline B_\epsilon$ and let $\epsilon\to0^+$. As $\Delta p=0$,
\[\ell B_{\ell,D}(p,p) =\int_{B_1}D^2h(\nabla p,\nabla p)\,dx+ \sum_{j=1}^n\int_{B_1}\partial_j p\,\nabla h\cdot\nabla\partial_j p\,dx .\]
For $p=e\cdot x$, only the first integral remains, and $B_{1,D}(p,p)=\int_{B_1}\partial_{ee}h\,dx\ge0$ since $h$ is convex. If $\ell\ge2$, each integrand in the sum is homogeneous of degree $2\ell-3$. Radial integration gives the factor $\frac1{n+2\ell-3}$, so by \eqref{flux} applied to $\partial_jp$,
\begin{equation}\label{recursion}
 \ell B_{\ell,D}(p,p)=\int_{B_1}D^2h(\nabla p,\nabla p)\,dx+ \frac{\sum_{j=1}^n B_{\ell-1,D}(\partial_j p,\partial_j p)}{n+2\ell-3}.
\end{equation}
Discarding the integral at each step down to degree one proves the lower bound in \eqref{comparison}. For the reverse estimate, put $x_I=x_{i_1}\cdots x_{i_{\ell-1}}$ and expand $\nabla p$ at zero,
\[(\ell-1)!\,\nabla p(x)=\sum_I x_I\nabla p_I,\qquad \sum_I x_I^2=|x|^{2\ell-2}\le1\quad(x\in B_1).\]
By Cauchy--Schwarz for the nonnegative form $D^2h(x)$,
\[((\ell-1)!)^2\int_{B_1} D^2h(\nabla p,\nabla p)\,dx \le\sum_I\int_{B_1}D^2h(\nabla p_I,\nabla p_I)\,dx =\sum_I B_{1,D}(p_I,p_I).\]
The upper bound follows by induction on $\ell$ in \eqref{recursion}. For general $D$, we average $h_D$ over rotations with a smooth approximate identity. The resulting support functions $h_j$ are smooth off zero and converge uniformly on the sphere, so we may pass to the limit in \eqref{firstform}.

Suppose $B_{1,D}(e\cdot x,e\cdot x)=0$ for some unit vector $e$. The nonnegative measures $\partial_{ee}h_j$ have no atom at zero, since the boundary term at radius $\epsilon$ in differentiating the bounded function $\partial_e h_j$ is $O(\epsilon^{n-1})$. Their masses on $B_1$ tend to zero by the formula for $B_{1,D}$, so $\partial_{ee}h_D=0$ there in distributions. On each smaller ball, the mollifications of $h_D$ are affine along $e$ for small mollifier radii, as is their uniform limit. Along the diameter parallel to $e$, the slopes $h_D(e)$ and $-h_D(-e)$ agree, which means $e\perp\spanof(D-D)$.

Conversely, for any such $e$, we may translate $D$ into $e^\perp$. Then $h_D(x+te)=h_D(x)$, and $B_{1,D}(e\cdot x,e\cdot x)=0$ by \eqref{flux}, valid for Lipschitz $h_D$ by weak integration by parts. In degree $\ell$, a polynomial $p$ belongs to the kernel precisely when every $p_I$ belongs to the linear kernel, by \eqref{comparison}. For each $e\in\spanof(D-D)$, the numbers $\partial_e p_I$ are, up to fixed factors, all the coefficients of $\partial_e p$.

Choose orthonormal axes diagonalizing $B_{1,D}$ on linear functions, with eigenvalues $\mu_1\le\cdots\le\mu_n$. Since $\|v_j\|^2=\omega_n$ for each coordinate on the sphere, the sum in \eqref{comparison} equals
\[\omega_n\sum_{j=1}^n\mu_j\sum_{|I|=\ell-1}|\partial_I\partial_j p|^2 .\]
The polynomials depending only on the first $s+1$ coordinates form a space of dimension $d_\ell(s+1)$ on which the sum is at most $C_{n,\ell}\mu_{s+1}\|p\|^2$. For the lower bound, keep only the terms with $j>s$ and replace $\mu_j$ by $\mu_{s+1}$. The remaining sum of squares without the weights vanishes precisely on the polynomials in the first $s$ variables. On the unit sphere of their orthogonal complement, its minimum is positive and independent of the axes by rotation. Since this complement has codimension $d_\ell(s)$, we get \eqref{ordered} by min--max on the two spaces.
\end{proof}

\begin{proof}[Proof of the estimates in Theorem~\ref{allranks}.]
With $D=C$ in \eqref{ordered}, we substitute \eqref{splitting} for degrees $\ell$ and one to get \eqref{crossrank}. For $s=n-1$, $c_nR\le\sigma_n-1\le C_nR$ by \eqref{fullstable} and \eqref{product}. It suffices to take $r_0$ so small that the quadratic error is at most half the linear lower bound in \eqref{crossrank}, which gives \eqref{localall}.
\end{proof}

\begin{proof}[Proof of \eqref{tworanks}.]
For $\ell=1$, $J_1=N_1=n$, and \eqref{tworanks} follows from \eqref{fullstable}. In degrees two and three, $R\le C_n(1-\frac{\ell}{\sigma_{J_\ell}})\le C_n(1-\frac{\ell}{\sigma_j})$ for $J_\ell\le j\le N_\ell$ by Propositions~\ref{second} and \ref{third}. Conversely, $\sigma_j-\ell\le C_n R$ when $R\le r_0$ by \eqref{specclose}, while $1-\frac{\ell}{\sigma_j}\le\frac{R}{r_0}$ when $R\ge r_0$.
\end{proof}

\section{Sharpness and the number of modes}\label{examples}

\subsection{Intersections of balls and their smooth approximations}
For $u=e\cdot x$ on a unit sphere centered at $c$, $\partial_\nu u-u=-e\cdot c$. When the centers lie in a $k$-plane $E$ and $e\in F=E^\perp$, this residual vanishes at every smooth point of the intersection. On rounding the intersection below, we need only consider the normals with small projection onto $E$.

Write $x=(y,z)\in E\oplus F$, $1\le k<n$, $d=n-k$. As $c$ ranges over the disk of radius $0<t<1$ in $E$, the maximum of $|y-c|$ is $|y|+t$, so
\begin{equation*}
 L_t=\bigcap_{c\in\overline B_t\cap E}\overline B_1(c) =\{(y,z)\mid (|y|+t)^2+|z|^2\le1\}.
\end{equation*}
In the terminology of \cite[Lemma~7.2, Eq.~(22)]{AF}, $L_t$ is the $(n-k)$-lens with subspace $F$ and radius $\sqrt{1-t^2}$. For $k=1$, it suffices to take the two endpoint balls, whose intersection minimizes volume among intersections of unit balls of the same surface area \cite[Main Theorem]{DTLens}. The domains $\Omega_{t,\rho}=\operatorname{int}((1-\rho)L_t+\rho\overline B_1)$, $0<\rho<1$, have the same $O(E)\times O(F)$ symmetry as $L_t$.

Parametrize the normal by $\theta=(p,a_p\eta)$ with $p\in B_1^k$, $a_p=\sqrt{1-|p|^2}$ and $\eta\in S^{d-1}$. At fixed $u=|y|+t$, the maximum of $x\cdot\theta$ is $s(u-t)+a_p\sqrt{1-u^2}$, where $s=|p|$. The maximum over $t\le u\le1$ occurs at $u=\max\{s,t\}$. Writing $r_t=\sqrt{1-t^2}$, we get
\[
 h_{L_t}(\theta)=\begin{cases}r_t a_p,&s\le t,\\1-ts,&s>t,\end{cases}
 \qquad
 X_{L_t}(\theta)=\begin{cases}(0,r_t\eta),&s\le t,\\
 ((1-\frac ts)p,a_p\eta),&s>t.\end{cases}
\]
At $s=1$, the support point is $((1-t)p,0)$. The two expressions for $h_{L_t}$ agree to first order across $s=t$ and have bounded second derivatives on their respective sides. Thus $h_{L_t}$ is $C^{1,1}$, with no singular part in its spherical Hessian.

When $|p|<t$, the support point $(0,r_t\eta)$ of $L_t$ is independent of $p$, so $X_{\Omega_{t,\rho}}=\rho\theta+(1-\rho)X_{L_t}$ has derivative $\rho I$ in the $k$ directions obtained by varying $p$. In the other $d-1$ directions, varying $\eta$ scales lengths by $\rho+(1-\rho)\frac{r_t}{a_p}$. For $|p|>t$, the support point of the rounded body is $\theta-(1-\rho)t(\frac{p}{|p|},0)$. Varying $p$ at fixed length gives $k-1$ principal radii equal to $1-\frac{(1-\rho)t}{|p|}$. The remaining $d$ radii are one, as $\frac p{|p|}$ stays fixed along a meridian and in the directions tangent to the $F$-sphere. All principal radii lie in $[\rho,1]$ almost everywhere.

The strictly convex domain $\Omega_{t,\rho}$ has $C^{1,1}$ boundary with normal $\nu(x)=\frac{x-\pi(x)}{\rho}$, where $\pi$ is the nonexpansive nearest point projection onto $(1-\rho)L_t$. As an intersection of unit balls, $L_t$ is a summand of $\overline B_1$ \cite[Theorem~3.2.5]{Schneider}. The centrally symmetric set $C$ with support function $(1-\rho)(1-h_{L_t})$ has circumcenter zero. Using $B_{1-t}\subset L_t$ and $h_{L_t}(e)=1-t$ for unit $e\in E$, we find
\begin{equation*}
 R(\Omega_{t,\rho})=(1-\rho) t,\qquad B_{1-(1-\rho) t}\subset\Omega_{t,\rho}\subset B_1.
\end{equation*}

\begin{lemma}\label{smoothing}
For $0<t,\rho<1$, there are smooth strictly convex domains $\Omega_\epsilon$ invariant under $O(E)\times O(F)$, with principal radii in $[\rho,1]$ and $B_{1-(1-\rho)t}\subset\Omega_\epsilon\subset B_1$. As~$\epsilon\to 0^+$,
\begin{equation}\label{smootherr}
\begin{gathered}
 d_H(\overline\Omega_\epsilon,\overline\Omega_{t,\rho})+\|M_\epsilon-M\|
   +\bigl||\Omega_\epsilon|-|\Omega_{t,\rho}|\bigr|\to 0,\\
 \max_{1\le j\le N}|\sigma_j(\Omega_\epsilon)-\sigma_j(\Omega_{t,\rho})|\to 0
 \quad\text{for each fixed }N.
\end{gathered}
\end{equation}
Here $M_\epsilon$ and $M$ are the centered boundary moment matrices of the two domains.
\end{lemma}
\begin{proof}
Let $\eta_\epsilon$ be a nonnegative smooth approximate identity on $SO(n)$, invariant under conjugation by $O(n)$ and of integral one with respect to normalized Haar measure $dA$. We take
\[h_\epsilon(\theta)=\int_{SO(n)}h_{\Omega_{t,\rho}}(A^{-1}\theta)\eta_\epsilon(A)\,dA.\]
Averaging the spherical Hessians in distributions gives $\rho I\le\nabla_S^2 h_\epsilon+h_\epsilon I\le I$ since rotations are isometries. Let $\Omega_\epsilon$ be the interior of the smooth strictly convex body with support function $h_\epsilon$. By conjugating $A$, one sees that $\Omega_\epsilon$ retains every orthogonal symmetry of $\Omega_{t,\rho}$. Also, $1-(1-\rho)t\le h_\epsilon\le1$. As $h_\epsilon\to h_{\Omega_{t,\rho}}$ in $C^1$, the bodies converge in Hausdorff distance and their characteristic functions in $L^1$.

For a convex body $D\subset\overline B_1$ with nonempty interior, let $I_D(\psi)=\int_{\partial D}\psi(x,\nu(x))\,dS$, with $\nu$ defined almost everywhere. Up to a dimensional factor, $I_D$ is integration against the support measure of order $n-1$ \cite[Sect.~4.2]{Schneider}. For two such bodies $D,D'$, their outer parallel bodies at distance two lie in $\overline B_3$. By Hug and Schneider \cite[Theorem~1.1]{HugSchneider}, for any Lipschitz function on $\overline B_1\times S^{n-1}$,
\begin{equation}\label{surfconv}
 |I_D(\psi)-I_{D'}(\psi)|\le C_n (\|\psi\|_\infty+\operatorname{Lip}\psi)\,d_H(D,D')^{1/2}.
\end{equation}
Taking $\psi=1,x_j,x_jx_k$ in turn gives convergence of the perimeters, boundary centroids and centered moments. By uniform approximation, the integrals also converge for continuous $\psi$.

For $w\in BV(\Omega_\epsilon)$, we apply the Gauss--Green formula to $|w|x$. Since $x\cdot\nu\ge1-(1-\rho)t$ on the boundary and $|x|\le1$,
\[(1-(1-\rho)t)\int_{\partial\Omega_\epsilon}|\operatorname{Tr}w|\,dS \le n\int_{\Omega_\epsilon}|w|\,dx+|Dw|(\Omega_\epsilon).\]
Here $|Dw|$ denotes total variation. At fixed $t,\rho$, the trace operators on $BV$ are uniformly bounded in $\epsilon$. Since the perimeters converge and the characteristic functions converge in $L^1$, we obtain the spectral convergence in \eqref{smootherr} by \cite[Theorem~4.1]{BGT}. In particular, $\sigma_j(\Omega_{t,\rho})\ge1$ for $j\ge1$.
\end{proof}

\subsection{The two groups of eigenvalues and the optimal indices}\label{scales}
On $\Omega=\Omega_{t,\rho}$, the boundary centroid is zero and $M=m_E P_E+m_F P_F$ by symmetry, where $P_F$ projects orthogonally onto $F$. Both moments equal $\omega_n+O_n((1-\rho)t)$ as $t\to0^+$ by \eqref{radbounds} and \eqref{smootherr}. For $u=e\cdot x$ with $|e|=1$, integration by parts gives $|\Omega|-\int_\Sigma u^2=\int_\Sigma u(\partial_\nu u-u)$.

Take first $e\in F$. Where $|p|>t$, the vectors $\nu$ and $x$ have the same $F$ component, so $\partial_\nu u=u$. For $|p|<t$, the support point is $(\rho p,|z|\eta)$ with $|z|=(1-\rho)r_t+\rho a_p$, and
\[u=|z|(e\cdot\eta),\qquad \partial_\nu u-u=(1-\rho)(a_p-r_t)(e\cdot\eta).\]
In the $p$ variables, the metric of the sphere is $I+\frac{p\otimes p}{a_p^2}$, of determinant $a_p^{-2}$. The $d-1$ orthogonal directions along the $\eta$-sphere have length factor $a_p$, so $d\theta=a_p^{d-2}\,dp\,d\eta$. Multiplying by the principal radii on $|p|<t$ gives
\[dS=\rho^k\left(\frac{|z|}{a_p}\right)^{d-1}d\theta =\rho^k\frac{|z|^{d-1}}{a_p}\,dp\,d\eta .\]
The integral of $(e\cdot\eta)^2$ over $S^{d-1}$ is $\omega_d$, also for $d=1$ with counting measure. Substituting $a_p-r_t=\frac{t^2-|p|^2}{a_p+r_t}$, we obtain
\[|\Omega|-m_F=(1-\rho)\rho^k\omega_d \int_{B_t^k}\frac{|z|^d(t^2-|p|^2)}{a_p(a_p+r_t)}\,dp .\]
Uniformly in $\rho$, $\frac{|z|^d}{a_p(a_p+r_t)}=\frac12+O_n(t^2)$ because $r_t\le|z|\le a_p\le1$ and $1-r_t=O(t^2)$. Since $\int_{B_t^k}(t^2-|p|^2)\,dp=\frac{2\omega_k}{k+2}t^{k+2}$, division by $m_F=\omega_n+O_n((1-\rho)t)$ gives
\begin{equation}\label{Fbounds}
 \frac{|\Omega|}{m_F}-1=(1-\rho)\rho^k t^{k+2} \left(\frac{\omega_k\omega_d}{(k+2)\omega_n}+O_{n,k}\bigl(t^2+(1-\rho)t\bigr)\right).
\end{equation}

In the $E$ directions, the main contribution comes from $|p|>t$. On summing over an orthonormal basis of $E$, one has $k(|\Omega|-m_E)=\int_\Sigma y\cdot(p-y)\,dS$. Here, $y=\rho p$ on $|p|<t$ and $y=(1-\frac{(1-\rho)t}{|p|})p$ on $|p|>t$. Taking account of the $k-1$ angular radii in the latter region gives
\[
\begin{aligned}
 k(|\Omega|-m_E)={}&(1-\rho)t\int_{|p|>t}|p|
 \left(1-\frac{(1-\rho)t}{|p|}\right)^k\,d\theta\\
 &+(1-\rho)\rho^{k+1}\int_{B_t^k\times S^{d-1}}
 \frac{|p|^2|z|^{d-1}}{a_p}\,dp\,d\eta .
\end{aligned}
\]
After division by $(1-\rho)t$, the second term is $O_{n,k}(\rho^{k+1}t^{k+1})$, since $a_p$ stays bounded below and $\int_{B_t^k}|p|^2\,dp=O_k(t^{k+2})$. In the first integral, put $s=\frac{(1-\rho)t}{|p|}$. As $0\le1-(1-s)^k\le ks$, we can replace $(1-s)^k$ by one with an error of at most $k(1-\rho)t|S^{n-1}|$. On $|p|<t$, $a_p^{d-2}$ stays bounded for small $t$, even when $d=1$, so extending the integral to the sphere adds at most $C_{n,k}t^{k+1}$. Using $\frac1k\int_{S^{n-1}}|P_E\theta|\,d\theta=\frac{\omega_k\omega_{n-1}}{\omega_{k-1}}$ from \eqref{projavg} and dividing by $m_E=\omega_n+O_n((1-\rho)t)$, we get
\begin{equation}\label{Ebounds}
 \frac{|\Omega|}{m_E}-1=(1-\rho)t \left(\frac{\omega_k\omega_{n-1}}{\omega_{k-1}\omega_n} +O_{n,k}\bigl((1-\rho)t+t^{k+1}\bigr)\right).
\end{equation}
At fixed $\rho$, $\frac{|\Omega|}{m_F}-1$ is of order $t^{k+2}=o(R^2)$. On $F$, we compare the squared residual in \eqref{ritzerr} pointwise with $u(\partial_\nu u-u)$, whose integral is exactly $|\Omega|-m_F$.
\begin{proposition}\label{twoscales}
There exists $t_0>0$ depending only on $n,k$ such that for $0<t<t_0$ and $0<\rho<1$, the first $n$ positive Steklov eigenvalues of $\Omega_{t,\rho}$ satisfy
\[
\begin{aligned}
 \frac{\sigma_j-1}{(1-\rho)\rho^k t^{k+2}}
 &=\frac{\omega_k\omega_d}{(k+2)\omega_n}
   +O_{n,k}\bigl(t^2+(1-\rho)t\bigr), &&1\le j\le d,\\[2pt]
 \frac{\sigma_j-1}{(1-\rho)t}
 &=\frac{\omega_k\omega_{n-1}}{\omega_{k-1}\omega_n}
   +O_{n,k}\bigl(t^{k+1}+(1-\rho)t\bigr), &&d<j\le n.
\end{aligned}
\]
The constants in the remainders are independent of $\rho$. For each $t,\rho$, one can choose a smooth domain with the same symmetries, principal radii in $[\rho,1]$ and $\frac34(1-\rho)t\le R\le(1-\rho)t$ whose eigenvalues satisfy the same expansions.
\end{proposition}
\begin{proof}
In coordinates adapted to $E\oplus F$, the Dirichlet-to-Neumann operator $\Lambda$ and $\Pi_1$ on each approximant in Lemma~\ref{smoothing} commute with all coordinate reflections. For small $t$, the functions $\Pi_1 x_i$ are nonzero by \eqref{leakage}, and each is odd in $x_i$ and even in the other variables. They form an orthogonal basis of the first cluster. As $\Lambda\Pi_1 x_i$ has the same parity as $\Pi_1 x_i$ in this basis, it is a multiple of $\Pi_1 x_i$. Coordinates related by a permutation within $E$ or within $F$ have the same eigenvalue.

For $u=e\cdot x$ with $e$ a unit vector in $F$, we can pass to the limit in the integrals of $(e\cdot(\nu-x))^2$ and $(e\cdot x)^2$ in \eqref{ritzerr} by \eqref{surfconv}. On the limiting surface, the residual vanishes for $|p|>t$. Where $|p|<t$, $|z|\ge r_t$ and $0\le a_p-r_t\le1-r_t$, so
\[(\partial_\nu u-u)^2 =\frac{(1-\rho)(a_p-r_t)}{|z|}\,u(\partial_\nu u-u) \le C(1-\rho)t^2\,u(\partial_\nu u-u).\]
After integration and division by $m_F$ in \eqref{ritzerr}, each subsequential limit $\lambda$ of the eigenvalue on $F$ satisfies
\[0\le\frac{|\Omega|}{m_F}-\lambda \le C_n(1-\rho)t^2\left(\frac{|\Omega|}{m_F}-1\right).\]
In the $E$ directions, we can use the absolute error $O_n((1-\rho)^2t^2)$ from \eqref{ritzerr} and \eqref{normalerror}. After division by $(1-\rho)t$, it is $O_n((1-\rho)t)$, within the remainder in \eqref{Ebounds}.

Let $\lambda_F,\lambda_E$ be the two limits along a common convergent subsequence. By \eqref{Fbounds} and \eqref{Ebounds} with the preceding errors, $0<\lambda_F-1\le C_n(1-\rho)\rho^kt^{k+2}$ and $\lambda_E-1\ge c_n(1-\rho)t$. Their ratio $\frac{\lambda_F-1}{\lambda_E-1}$ is at most $C_n\rho^kt^{k+1}<1$ for $t<t_0$ independently of $\rho$. By \eqref{smootherr}, the first $d$ positive eigenvalues of $\Omega_{t,\rho}$ equal $\lambda_F$ and the next $k$ equal $\lambda_E$.

Choose a smooth approximant with Hausdorff error at most $\frac14(1-\rho)t$ and error at most $t^{k+1}(\lambda_F-1)$ in each of the first $n$ positive eigenvalues. Since $0<\lambda_F-1\le\lambda_E-1$, the relative error in each of the two eigenvalue shifts is at most $t^{k+1}$, which is within the stated remainders since $k\ge1$. As the approximant contains $B_{1-(1-\rho)t}$ and $R$ changes by at most the Hausdorff error, $\frac34(1-\rho)t\le R\le(1-\rho)t$.
\end{proof}

\begin{proof}[Sharpness of \eqref{bestindividual} and \eqref{blke}.]
When $k<n$, fix $0<\rho<1$ and reduce the Hausdorff error in Proposition~\ref{twoscales} to at most $(1-\rho)t^2$. Then $R\sim(1-\rho)t$ as $t\to0^+$ and $\frac{\sigma_j-1}{R}\to\frac{\omega_k\omega_{n-1}}{\omega_{k-1}\omega_n}$ at each of the last $k$ indices of the first cluster. For $k=n$, the balls $B_{1-t}$ have $R=t$ and $\sigma_j=\frac1{1-t}$ throughout the cluster. In either case, the first term of \eqref{blke} tends to the right side.
\end{proof}

\begin{proof}[Sharpness in Theorem~\ref{mainone}.]
Set $k=n-r$ and $\rho=\frac1K$. On the smooth domains in Proposition~\ref{twoscales},
\[R\asymp_n(1-\rho)t,\qquad \sigma_r-1\asymp_n(1-\rho)\rho^k t^{k+2} \asymp_n\frac{K}{(K-1)^{k+1}}R^{k+2}.\]
For fixed $K$, no exponent larger than $\frac1{k+2}$ is possible in the bound for $R$ in terms of $\sigma_r-1$, as we see by letting $t\to0^+$. Uniformly in $K$, we also have $\frac{R^{k+2}}{\sigma_r-1}\ge c_n\frac{(K-1)^{k+1}}{K}$, matching \eqref{sharpK} with $a\le1$.
\end{proof}

\begin{proof}[Sharpness in Theorems~\ref{mainmany} and \ref{allranks}.]
Take $k=1$ and $E=\R e_1$. Fix $\ell\ge1$ and put $m=d_\ell(n-1)$. When $m=0$, $J_\ell=N_{\ell-1}+1$ is already the first index of the cluster. Suppose $m>0$. On either face of the lens $L_t=\overline B_1(te_1)\cap\overline B_1(-te_1)$, every $p\in H_\ell(\R^{n-1})$ independent of $x_1$ satisfies $\partial_\nu p=(x\pm te_1)\cdot\nabla p=\ell p$. The common edge has surface measure zero.

Fix $t>0$ small enough for \eqref{leakage} and \eqref{localall}. As $\rho\to0^+$, choose smooth approximations of $\Omega_{t,\rho}$ with Hausdorff errors tending to zero. They contain $B_{1-t}$ and converge to $L_t$, so $R\to t$ by central symmetry and $h_{L_t}(e_1)=1-t$. Taking $\psi(x,\nu)=(\nabla p(x)\cdot\nu-\ell p(x))^2$ and $p(x)^2$ in \eqref{surfconv}, we obtain on the approximating boundaries $\Sigma$
\[\|\partial_\nu p-\ell p\|_\Sigma^2\to0,\qquad \|p\|_\Sigma^2\to\int_{\partial L_t}p^2\,dS ,\]
uniformly on the unit sphere of $H_\ell(\R^{n-1})$ by polarization in a fixed basis. A harmonic polynomial vanishing on $\partial L_t$ vanishes identically, so the limiting norm has a positive minimum on this sphere. By \eqref{leakage}, the projected norms $\|\Pi_\ell p\|_\Sigma$ stay bounded away from zero there. As $\Pi_\ell$ commutes with $\Lambda$,
\[\frac{\|(\Lambda-\ell I)\Pi_\ell p\|_\Sigma}{\|\Pi_\ell p\|_\Sigma} \le\frac{\|\partial_\nu p-\ell p\|_\Sigma}{\|\Pi_\ell p\|_\Sigma}\to0 .\]
The projected space has dimension $m$. By min--max for $(\Lambda-\ell I)^2$, at least $m$ eigenvalues of $\Lambda$ in the cluster lie within $o(1)$ of $\ell$. For $J_\ell\le j\le N_\ell$, $\sigma_j-\ell\ge\frac12 c_{n,\ell}t$ eventually by \eqref{localall}, so precisely the first $m$ approach $\ell$.

The same sequence works for all three degrees in Theorem~\ref{mainmany} if $t$ is sufficiently small. In dimension two, $d_\ell(1)=0$ for $\ell\ge2$. At the preceding index $N_{\ell-1}$, the ball $B_{(\ell-1)/\ell}$ has $\sigma_{N_{\ell-1}}=\ell$ but $R=\frac1\ell$.
\end{proof}

In degree four, one could deduce $\sigma_{N_3+1}\ge4$ from \eqref{weightid} and \eqref{spectral} if every harmonic $f$ smooth up to $\Sigma$ satisfied $3\mathcal E(f)\le\int_\Omega W|D^2f|^2$ whenever $\int_\Omega W^{j-1}D^jf=0\quad (1\le j\le3)$.
As the three symmetric trace-free tensors have at most $N_3$ independent components in all, we can impose these conditions on a nonzero $f\in U_{N_3+1}$. In trying to apply \eqref{sqmean} once more, one would need an estimate for the mean Hessians of the auxiliary Neumann solutions, even though $D^3f$ itself has zero $W^2$-mean.

\section*{Statements and Declarations}
\addcontentsline{toc}{section}{Statements and Declarations}
\subsection*{Use of generative artificial intelligence}
From July to December 2026, the author used ChatGPT to search for relevant literature, follow recent preprints and discuss possible approaches to the problem studied in this paper. The author also used ChatGPT to identify steps in the proofs and citations that required further checking, to translate passages between Chinese and English, and to help edit the language and formatting of the author's drafts. The author takes responsibility for the entire content of this paper.

\renewcommand{\bibsection}{\section*{\refname}\addcontentsline{toc}{section}{\refname}}
\setlength{\bibsep}{0.32em}

\end{document}